\documentclass[11pt]{amsart}
\usepackage[a4paper,margin=100pt]{geometry}
\normalsize
\usepackage[T1]{fontenc}
\usepackage{lmodern}
\usepackage{amssymb,graphicx,xcolor,tikz}
\usepackage[
    colorlinks=true,
    citecolor=blue,
    linkcolor=black,
    urlcolor=blue
]{hyperref}

\hypersetup{pdftitle={Stably exponentially mixing endomorphisms},
pdfauthor={Maisam Hedyehloo, Meysam Nassiri, Hesam Rajabzadeh, Ali Tahzibi}}
\numberwithin{equation}{section}
\newtheorem{theorem}{Theorem}[section]
\newtheorem{lemma}[theorem]{Lemma}
\newtheorem{proposition}[theorem]{Proposition}
\newtheorem{corollary}[theorem]{Corollary}
\newtheorem*{theorem*}{Theorem}
\newtheorem{theoremain}{Theorem}

\theoremstyle{definition}
\newtheorem{definition}[theorem]{Definition}
\theoremstyle{remark}
\newtheorem{remark}[theorem]{Remark}
\newcommand{\conorm}{\mathbf{m}}
\newcommand{\R}{\mathbb R}
\DeclareMathOperator{\diam}{diam}

\begin{document}
\title{Stably exponentially mixing endomorphisms}
\author[M. Hedyehloo]{Maisam Hedyehloo}
\address{School of Mathematics, Institute for Research in Fundamental Sciences (IPM), P.O. Box 19395-5746, Tehran, Iran}
\email{maisam.hedyehloo@ipm.ir}

\author[M. Nassiri]{Meysam Nassiri}
\address{School of Mathematics, Institute for Research in Fundamental Sciences (IPM), P.O. Box 19395-5746, Tehran, Iran}
\email{nassiri@ipm.ir}
\author[H. Rajabzadeh]{Hesam Rajabzadeh}
\address{School of Mathematics, Institute for Research in Fundamental Sciences (IPM), P.O. Box 19395-5746, Tehran, Iran}
\email{rajabzadeh@ipm.ir}
\author[A. Tahzibi]{Ali Tahzibi}
\address{ICMC - USP, Sao Carlos, Brazil}
\email{tahzibi@icmc.usp.br}
\date{}
\begin{abstract}
We prove the existence of a $C^1$-open set of  exponentially mixing smooth endomorphisms beyond uniform hyperbolicity. Given an arbitrary $C^1$ uniformly expanding endomorphism of a closed connected manifold of dimension $d > 1$, we construct a $C^1$-open set of topologically exact endomorphisms within the isotopy class of the initial map, each admitting a hyperbolic saddle fixed point, such that every $C^\infty$ map in this set is exponentially mixing with respect to its unique absolutely continuous invariant probability measure (which is equivalent to volume). Moreover, the construction is flexible enough either to preserve a dominated splitting of any prescribed index or to destroy all dominated splittings.

Our approach combines geometric constructions and local perturbations controlling inverse-branch weights with the spectral theory of transfer operators. The primary mechanism is the framework of virtually expanding endomorphisms introduced by M.~Tsujii.
\end{abstract}
\maketitle

\section{Introduction}\label{sec:intro}

One of the main goals in smooth dynamical systems is to understand
their long-term statistical behavior. Although the evolution of a
dynamical system is deterministic, its orbits may show interesting
statistical properties. One important property is mixing, which
describes how observations made at different times become less
dependent as time increases. The decay of correlations measures
the speed of this process, and exponential mixing gives a
particularly strong form of such decay. A natural question is
to understand which dynamical conditions lead to exponential
mixing and whether this property remains true under small
perturbations. 
A map $f:M\to M$
preserving a probability measure $\nu$ is mixing if
\[
 \nu(A\cap f^{-n}B)\longrightarrow\nu(A)\nu(B)
\]
for all measurable sets $A,B$. Exponential mixing specifies a rate of decay
for correlations of observables in prescribed regularity classes. For the
invariant probabilities constructed below and every $0<\alpha\le1$,
we obtain constants $C_\alpha>0$ and
$0<\lambda_\alpha<1$ such that
\begin{equation}\label{eq:intro-decay}
 \left|\int_M u\,(w\circ f^n)\,d\nu
             -\int_M u\,d\nu\int_M w\,d\nu\right|
 \le C_\alpha\lambda_\alpha^n\|u\|_{C^\alpha}\|w\|_{L^\infty(\nu)} .
\end{equation}
This estimate holds for $u\in C^\alpha(M)$, $w\in L^\infty(\nu)$ and
$n\ge0$.

Exponential decay of H\"older correlations is classical in uniformly
hyperbolic dynamics. On a topologically
mixing basic set for an Axiom~A diffeomorphism, equilibrium measures of
H\"older potentials have this property \cite{Bowen75}. The mixing
assumption matters, since transitivity alone may leave a finite cyclic
decomposition. Smooth uniformly expanding maps on connected closed
manifolds are topologically exact and admit a unique absolutely continuous
invariant probability with a strictly positive smooth density and
exponential decay of correlations
\cite{Baladi_PositiveTransferOperators_2000}. The stability of uniform
expansion under $C^1$ perturbations provides a model for seeking robust
statistical properties beyond uniform hyperbolicity.

One direction is to replace uniform expansion by expansion along almost
every orbit. Such asymptotic expansion does not by itself determine a
mixing rate. Young's inducing schemes relate decay of correlations to
the tails of return times \cite{Young1998,Young1999}; for non-uniformly
expanding maps, Alves--Luzzatto--Pinheiro and Gou\"ezel relate these
tails to the time needed for expansion to become effective
\cite{AlvesLuzzattoPinheiro2005,GouezelTails}.
Alves--Bonatti--Viana constructed $C^1$-open families of non-uniformly
expanding local diffeomorphisms by local deformations of expanding maps
that create periodic saddles; their estimates also give exponential
expansion-time tails \cite[Appendix~A]{AlvesBonattiViana2000}.
Note that none of these results guarantees genuine exponential mixing; rather, they establish stretched-exponential decay of correlations, of the form $\exp(-n^\eta)$ for some $0<\eta<1$.

A second direction retains uniform separation between invariant bundles,
as in partial hyperbolicity and dominated splitting
\cite{BonattiDiazViana2005}. For endomorphisms, domination is naturally
defined over the inverse-limit space. We use this convention throughout. The works of Bonatti--Viana and
Alves--Bonatti--Viana established the existence of physical measures
under mostly contracting and non-uniformly expanding central behaviour
\cite{BonattiViana2000,AlvesBonattiViana2000}. Subsequent work developed
their quantitative statistical properties. Dolgopyat and Castro proved
exponential mixing for suitable mostly contracting systems
\cite{Dolgopyat2000,Castro2004}, while Alves--Li related decay of
correlations for partially hyperbolic attractors to exponential or
stretched exponential expansion-time tails, allowing an iterate when
necessary \cite{AlvesLi2015}.
Yang obtained exponential decay of H\"older correlations for physical
measures of suitable iterates in the mostly expanding setting
\cite{Yang2023}.
These results concern SRB measures, whose absolute continuity along
unstable manifolds does not in general imply equivalence to ambient
volume.

The choice of invariant measure is also essential when comparing mixing
results. Castro--Varandas proved a spectral gap for suitable potentials of
small variation on a class of
non-uniformly expanding maps; their examples include deformations of
expanding toral maps with a saddle and an exponentially mixing measure
of maximal entropy \cite{CastroVarandas2013}. Related results under
weaker assumptions on inverse branches were obtained by
Bocker--Bortolotti--Castro--Santana \cite{BockerBortolottiCastroSantana2026}.
The reference measures in these results are conformal measures, and
equivalence to Riemannian volume is not part of their general conclusions.
For absolutely continuous measures, Castorrini--Liverani obtain
exponential mixing for mixing
physical measures of two-dimensional endomorphisms under domination and
quantitative transversality assumptions \cite{CastorriniLiverani2022}.

Here,  in this paper we combine exponential mixing with respect to a measure in the Lebesgue class
with robust control of domination.
In the isotopy class of every uniformly expanding endomorphism, we
construct $C^1$-open families of topologically exact maps with a saddle,
such that every $C^\infty$ member is exponentially mixing for an invariant
probability equivalent to volume. The construction can either exclude
every dominated splitting or preserve the index of a given one, without
replacing the reference map by an iterate.

A framework particularly suited to this construction is Tsujii's notion
of \emph{virtual expansion}
\cite{Tsujii_VirtuallyExpandingDynamics_2023}. Instead of requiring
uniform expansion of $D_xf$ at every point, this condition controls an
inverse-Jacobian-weighted sum of inverse powers of cotangent expansion
across all preimages of a given point. Expansion along some branches
can compensate for weaker expansion, or even contraction, along another
branch. The condition thus concerns the collective behaviour of inverse
branches and does not require an invariant splitting.

Tsujii proved that virtual expansion at order $\mu$ makes the
Perron--Frobenius operator of a $C^\infty$ local diffeomorphism
quasi-compact on $H^\mu(M)$. Quasi-compactness alone allows additional
eigenvalues on the unit circle. In our setting, topological exactness
and the regularity of invariant densities eliminate these obstructions
and give exponential mixing. Virtual expansion is $C^1$-open, whereas
the Sobolev theorem used here requires $C^\infty$ regularity. Accordingly,
our neighbourhoods are $C^1$-open and the statistical assertions below
concern their $C^\infty$ members. 
Throughout the paper, $M$ is a closed connected smooth manifold of dimension
$d\ge2$, equipped with a Riemannian volume. Isotopy means a path through local
diffeomorphisms in the $C^1$ topology.

\begin{theoremain}\label{thm:main:exp-mix-general}
Let $f_0:M\to M$ be a $C^1$ uniformly expanding endomorphism. Its isotopy class contains a nonempty $C^1$-open set $\mathcal U$ of topologically exact local diffeomorphisms with a hyperbolic saddle fixed point and no dominated splitting. Moreover, every $C^\infty$ map $f\in\mathcal U$ has a unique absolutely continuous invariant probability $\nu_f$ equivalent to volume, and $(f,\nu_f)$ is exponentially mixing in the sense of~\eqref{eq:intro-decay}.
\end{theoremain}

When the reference map already has a dominated splitting, the local
modification can instead retain its index and turn the corresponding
slow directions into stable directions at the saddle.

\begin{theoremain}\label{thm:main:dominated}
Let $f_0:M\to M$ be a $C^1$ uniformly expanding endomorphism with a dominated splitting of slow dimension $k$. Its isotopy class also contains a nonempty $C^1$-open set $\mathcal V$ of topologically exact local diffeomorphisms with a dominated splitting of the same index and a hyperbolic saddle fixed point of stable index $k$. Every $C^\infty$ map $f\in\mathcal V$ has a unique absolutely continuous invariant probability $\nu_f$ equivalent to volume. 
Moreover, $(f,\nu_f)$ is exponentially mixing in the sense of~\eqref{eq:intro-decay}.
\end{theoremain}

For each prescribed $\mu>0$, the neighbourhoods can be chosen to consist of $\mu$-virtually expanding maps. They may depend on $\mu$, and the constants in~\eqref{eq:intro-decay} may depend on the smooth map.

Bonatti--D\'iaz--Pujals proved that a $C^1$-robustly transitive diffeomorphism admits a dominated splitting \cite{BonattiDiazPujals2003}. For endomorphisms, Lizana--Pujals constructed robustly transitive toral examples with a saddle and no dominated splitting \cite{LizanaPujals}. Andersson--Carrasco--Saghin obtained $C^1$-open families of area-preserving endomorphisms of $\mathbb T^2$ without domination and with exponents of opposite signs almost everywhere. In the classes they treat whose linear part has no eigenvalue of modulus one, they also obtain families whose $C^2$ members have Bernoulli natural extensions \cite{andersson-composito2025}. Their Bernoulli conclusion leaves the rate of decay of H\"older correlations open. Our open sets lie in the full space of local diffeomorphisms, and their smooth members satisfy~\eqref{eq:intro-decay} in the Lebesgue class.

The hypothesis of the existence of a uniformly expanding endomorphism on $M$ includes tori and, more generally, all closed flat
manifolds \cite{EpsteinShub1968}.
It also imposes topological restrictions. By the classification of
expanding maps, $M$ is homeomorphic
to an infranilmanifold; in particular, it is aspherical and its
fundamental group is virtually nilpotent \cite{Gromov1981,Dekimpe2012}.
This excludes spheres and closed orientable surfaces of genus at least two.
Not every infranilmanifold admits an expanding map: existence is
characterized by a positive grading of the Lie algebra of its covering
nilpotent Lie group \cite{DekimpeDere2016,Dere2017}.
On $\mathbb T^d$, any integer matrix all of whose eigenvalues have
modulus greater than one gives an expanding reference map. A gap in
eigenvalue moduli at index $k$ gives the dominated splitting required
in Theorem~\ref{thm:main:dominated}.

\subsection{Ideas of the proof}
The Perron--Frobenius operator describes the evolution of densities, and a spectral gap gives exponential decay of correlations \cite{Ruelle_ThermodynamicFormalism_1978,Ruelle_LocatingResonances_1986}. For hyperbolic diffeomorphisms, anisotropic spaces account for the different behaviour along stable and unstable directions \cite{Blank_Keller_Liverani_RPF_2002,Gouezel_Liverani_2006,Baladi_Tsujii_AnisotropicSpaces_2007}. Here the multiplicity of inverse branches makes it possible to use an ordinary Sobolev space.

To verify virtual expansion after inserting a saddle, we use the invariant density of the smooth expanding reference map. Its inverse-Jacobian weights sum to one on every fibre. At most one preimage lies in the region where the conorm can fall below one, and its reference weight is uniformly smaller than one. If contraction there is sufficiently weak, expansion along the remaining branches gives the required strict inequality.

We perform the local surgery by following a path of derivatives with a logarithmic radial cutoff. In the dominated case the path preserves strict cones. In the other construction the returns on two periodic orbits force any dominated splitting to have odd index on one and even index on the other. To prove exactness, we find in each open set a point whose orbit eventually avoids the saddle region. Expansion along that orbit gives a ball of fixed radius, and a further iterate covers $M$. At a Sobolev order greater than $d/2$, the invariant densities provided by Tsujii are continuous. Exactness gives positivity and excludes the other peripheral eigenvalues, yielding~\eqref{eq:intro-decay}.

\medskip

\noindent\textbf{Organization of the paper.}
Section~\ref{sec:pre} introduces the required preliminaries and notations. In Section~\ref{sec:VE} we give a geometric interpretation of virtual expansion and prove the weighted criterion. Section~\ref{sec:elementary-perturbations} develops the local perturbation arguments. Section~\ref{sec:construction-VE} constructs the two open sets and proves exactness. Section~\ref{sec:proof-exp-mix} establishes exponential mixing. Section~\ref{sec:open-problems} discusses further questions. Appendix~\ref{sec:nonuniform-expansion} gives
the additional conclusion on Lyapunov exponents,
while Appendix~\ref{sec:essential-radius-VE}
establishes the exact relation between virtual
expansion and the essential spectral radius.
\subsection*{Acknowledgments.} 
The authors are grateful to Masato Tsujii, Sylvain Crovisier, Stefano Luzzatto, Fatemeh Helen Ghane, Abbas Fakhari, and Amin Talebi for their helpful comments and valuable discussions. The first author acknowledges financial support from INSF Grant No. 4001845 and thanks ICMC-USP, S\~{a}o Carlos, Brazil, for its hospitality during his visit, when part of this work was written.

\section{Preliminaries} \label{sec:pre}

\subsection{Basics of smooth dynamics}
Throughout the paper, we assume $M$ is a compact connected boundaryless smooth Riemannian manifold of dimension $d \geq 2$. We denote the induced norm on the tangent and cotangent bundles by $\|\cdot\|$, and the inner product on the tangent space $T_x M$ of $x$ by $\langle \cdot, \cdot \rangle_x$, or simply $\langle \cdot, \cdot \rangle$.

An endomorphism of $M$ is a differentiable map $f : M \to M$ of class $C^r$ with $r \ge 1$. We consider the $C^1$ topology on this space.

Every $C^1$ local diffeomorphism $f : M \to M$ is a finite covering, since its image is open and closed and it is proper. We write $|\deg(f)| = \# f^{-1}(y)$ for its covering degree. This notation counts sheets also when $M$ is nonorientable. On an oriented manifold it agrees with the absolute value of the signed degree. The Jacobian with respect to Riemannian volume is denoted by $J_x f$; in orthonormal frames, $J_x f = |\det D_x f|$. These definitions also apply on nonorientable manifolds. Write $\conorm(A) = \inf_{\|v\|=1}\|Av\|$ for the conorm.

An endomorphism is topologically transitive if, for every pair of nonempty open sets $U, V$, some $n \ge 0$ satisfies $f^n(U) \cap V \ne \varnothing$. An endomorphism $f$ is topologically mixing if for any two non-empty open sets $U, V \subset M$, there exists an integer $N > 0$ such that $f^n(U) \cap V \ne \varnothing$ for all $n > N$. It is robustly topologically mixing if all its $C^1$-nearby maps are topologically mixing. Furthermore, $f$ is topologically exact if for every non-empty open set $V \subset M$, there exists an integer $N > 0$ such that $f^N(V) = M$. See \cite{Katok_Hasselblatt_1995}.

We say $f$ is uniformly expanding if
\[
    \lim_{n \to \infty} \left( \inf_{(x,v) \in T^1 M} \|D_x f^n(v)\| \right)^{1/n} > 1,
\]
where $T^1 M = \{(x,v) \in TM : \|v\| = 1\}$. This is equivalent to the existence of an adapted Riemannian metric in which $\conorm(Df) > \lambda > 1$ everywhere. One may smooth a continuous adapted metric after slightly decreasing $\lambda$. In this metric every ball $B(x,r)$ maps onto $M$ under $f^n$ as soon as $\lambda^{-n}\operatorname{diam}M < r$. Indeed, a minimizing geodesic from $f^n(x)$ to any $y$ lifts from $x$ to a path of length at most $\lambda^{-n}\operatorname{diam}M$. Thus $f$ is topologically exact.

We say $f$ is volume expanding if
\[
    \lim_{n \to \infty} \left( \inf_{x \in M} J_x f^n \right)^{\frac{1}{n}} > 1.
\]
These limits exist by supermultiplicativity of the infima (equivalently, subadditivity after taking negative logarithms). Both uniform and volume expansion are open conditions in the $C^1$ topology.

By a bi-infinite orbit of $f$, we mean a sequence $(x_n)_{n \in \mathbb{Z}} \subset M$ such that $f(x_i) = x_{i+1}$ for all $i \in \mathbb{Z}$. Let $\widehat{M}_f$ be the compact space of all such orbits and let $\widehat{f}$ be the shift. A dominated splitting of index $\kappa \in \{1, \dots, d-1\}$ is a continuous invariant splitting of the pullback tangent bundle
\[
    T_{x_0} M = E(\widehat{x}) \oplus F(\widehat{x}), \quad \dim E = \kappa, \quad \|D_{x_0} f^N |_{E(\widehat{x})}\| \le \tfrac{1}{2} \conorm(D_{x_0} f^N |_{F(\widehat{x})})
\]
for a single integer $N \ge 1$ and all $\widehat{x} \in \widehat{M}_f$. Invariance means equality of the images with the corresponding subspaces at $\widehat{f}\widehat{x}$. If the subspaces depend only on $x_0$, we explicitly call this a splitting over $M$.

We take isotopies through local diffeomorphisms. Precomposition with a diffeomorphism isotopic to the identity preserves this isotopy class.

Now let $F : M \to M$ be a $C^\infty$ uniformly expanding reference map. It has a unique absolutely continuous invariant probability $\omega = v\,\mathrm{vol}$, with $v$ of class $C^\infty$ and everywhere positive \cite{Baladi_PositiveTransferOperators_2000}. Fix a smooth adapted metric with $\conorm(DF) > a_F > 1$. We use the weighted Jacobian $J_x(F,\omega)$ defined in Section~\ref{subsec:virtual-expansion-definition}. Invariance under $F$ gives
\begin{equation}\label{eq:normalized-weights}
    \sum_{F(z)=y} J_z(F,\omega)^{-1} = 1, \qquad
    \tau := \max_{z \in M} J_z(F,\omega)^{-1} < 1.
\end{equation}
Indeed $|\deg(F)| \ge 2$, since $\int_M J_x F\,d\mathrm{vol}(x) = |\deg(F)|\mathrm{vol}(M)$ and $J_x F > a_F^d$ for every $x \in M$. The weights in each fibre are positive and uniformly bounded below.

\subsection{Linear Algebraic Notations}
For a $d\times d$ real matrix $A$, the quantities $\|A\|,\mathbf{m}(A)$ are the largest and smallest singular values of $A$,
respectively, where the singular values are the square roots of the
eigenvalues of $A^\top A$.
The conorm satisfies the standard estimates
\begin{equation}\label{eq:conorm_add}
\mathbf{m}(A+B)\geq \mathbf{m}(A)-\|B\|,
\qquad
\big|\mathbf{m}(A)-\mathbf{m}(B)\big|
\leq \|A-B\|.
\end{equation}
Moreover, the conorm is supermultiplicative:
\[
\mathbf{m}(AB)\geq \mathbf{m}(A)\mathbf{m}(B).
\]

We denote the $d\times d$ identity and zero matrices by $I_d$ and
$0_d$, or simply by $I$ and $0$ when the dimension is clear.
For square matrices $A_1,\ldots,A_k$, we write
$\operatorname{diag}(A_1,\ldots,A_k)$ for the corresponding block
diagonal matrix.

Let $\operatorname{GL}(d,\mathbb{R})$ denote the group of invertible
$d\times d$ real matrices. For every $A\in\operatorname{GL}(d,\mathbb{R})$,
we have
\(
\mathbf{m}(A)=\|A^{-1}\|^{-1}.
\)
The group $\operatorname{GL}(d,\mathbb{R})$ has two connected components,
distinguished by the sign of the determinant.

We denote by $\operatorname{O}(d)$ the orthogonal group, consisting of
matrices $Q$ satisfying $Q^\top Q=I_d$. Equivalently,
$\|Q\|=\mathbf{m}(Q)=1$.
Its identity component is the special orthogonal group
$\operatorname{SO}(d)$, consisting of orthogonal matrices with
determinant one. In particular, two orthogonal matrices can be joined
by a smooth path in $\operatorname{O}(d)$ if and only if their
determinants have the same sign.

By the singular value decomposition, every real $d\times d$ matrix
$A$ can be written as
\(
A=Q_1 D Q_2^\top,
\)
where $Q_1,Q_2\in\operatorname{O}(d)$ and $D$ is a diagonal matrix
whose diagonal entries are the singular values of $A$.
If $\det A>0$, the matrices $Q_1$ and $Q_2$ can both be chosen in
$\operatorname{SO}(d)$.
When $A$ is symmetric, the spectral theorem gives
\(
A=Q^\top DQ,
\)
where $Q\in\operatorname{O}(d)$ and $D$ is diagonal with the real
eigenvalues of $A$ on its diagonal.

Finally, every invertible matrix $A$ admits a polar decomposition
\[
A=QS,
\qquad
Q\in\operatorname{O}(d),
\qquad
S=(A^\top A)^{1/2},
\]
where $S$ is symmetric and positive definite. The eigenvalues of
$S$ are precisely the singular values of $A$.

\subsection{Linear operators on Banach spaces}
\label{subsec:linear-operators}

Let $(\mathcal B,\|\cdot\|)$ be a complex Banach space.
A linear operator $L:\mathcal B\to\mathcal B$ is called
\emph{bounded} if
\[
 \|L\|:=\sup_{\|v\|=1}\|Lv\|<\infty.
\]
Its \emph{spectrum} is
\(
 \sigma(L):=\{\lambda\in\mathbb C:
              \lambda I-L\text{ has no bounded inverse}\}\). \\

In finite dimension the spectrum consists precisely of the
eigenvalues. In infinite dimension it may also contain spectral
values which are not eigenvalues. The \emph{spectral radius} is
\begin{equation}\label{eq:spectral-radius-formula}
 \rho(L):=\sup_{\lambda\in\sigma(L)}|\lambda|
 =\lim_{n\to\infty}\|L^n\|^{1/n}
 =\inf_{n\geq1}\|L^n\|^{1/n},
\end{equation}
where the last two equalities are the spectral-radius formula.

We use the following convention for the \emph{essential spectrum}.
A point $\gamma\in\sigma(L)$ belongs to $\sigma_{\mathrm{ess}}(L)$
if at least one of the following holds:
\begin{enumerate}
 \item the range of $\gamma I-L$ is not closed;
 \item the generalized eigenspace
       $\bigcup_{r\geq1}\ker((\gamma I-L)^r)$ is infinite-dimensional;
 \item $\gamma$ is an accumulation point of
       $\sigma(L)\setminus\{\gamma\}$.
\end{enumerate}
We define \emph{essential spectral radius} by $ \rho_{\mathrm{ess}}(L)
 :=\sup_{\gamma\in\sigma_{\mathrm{ess}}(L)}|\gamma|$. Also, the \emph{essential norm}
of $L$ is
\begin{equation}\label{eq:essential-norm}
 \|L\|_{\mathrm{ess}}
 :=\inf_{K\in\mathcal K(\mathcal B)}\|L-K\|,
\end{equation}
where $\mathcal K(\mathcal B)$ denotes
the compact operators on $\mathcal B$. 
This quantity measures the part of $L$ that cannot be removed by a compact
perturbation. The essential spectral radius satisfies
\begin{equation}\label{eq:essential-radius-formula}
 \rho_{\mathrm{ess}}(L)
 =\lim_{n\to\infty}\|L^n\|_{\mathrm{ess}}^{1/n}
 =\inf_{n\geq1}\|L^n\|_{\mathrm{ess}}^{1/n}.
\end{equation}
These standard facts, together with the spectral
decomposition used below, are discussed in
\cite{Hennion_Herve_2001_quasicompact}. Both spectral radii are unchanged by replacing the
norm of $\mathcal B$ by an equivalent norm, although the operator
norm and the essential norm may change.
For every $r>\rho_{\mathrm{ess}}(L)$, the set
\[
 \sigma(L)\cap\{z\in\mathbb C:|z|\geq r\}
\]
consists of finitely many isolated eigenvalues of finite algebraic
multiplicity. Thus the essential spectral radius separates the
remaining spectrum from the discrete spectral values that may
govern the leading asymptotic behaviour of $L^n$.
On a Hilbert space we shall also use the identity
\begin{equation}\label{eq:essential-Hilbert-identity}
 \|T\|_{\mathrm{ess}}^2=\|TT^*\|_{\mathrm{ess}},
\end{equation}
where $T^*$ denotes the Hilbert-space adjoint.
An operator $L$ is called \emph{quasi-compact} if
$\rho_{\mathrm{ess}}(L)<\rho(L)$.
It has a \emph{spectral gap} if
\[
 \begin{gathered}
 L=\lambda\Pi+N,\qquad \Pi^2=\Pi,\qquad
 \operatorname{rank}\Pi=1,\\
 \Pi N=N\Pi=0,\qquad \rho(N)<|\lambda|,
 \end{gathered}
\]
where $\Pi$ and $N$ are bounded operators. Then
$L^n=\lambda^n\Pi+N^n$ for $n\geq1$. By the spectral-radius
formula, for every $r$ with $\rho(N)<r<|\lambda|$ there is $C_r>0$
such that
\[
 \|N^n\|\leq C_r r^n\qquad(n\geq0).
\]
Consequently,
\[
 \|\lambda^{-n}L^n-\Pi\|
 \leq C_r\left(\frac{r}{|\lambda|}\right)^n
 \qquad(n\geq1),
\]
so the normalized iterates converge exponentially to $\Pi$ in
operator norm.

\begin{theorem}[{\cite[p.~8]{Sarig_IntroductionTransferOperator_2020}}]
\label{thm:spectral-gap}
Suppose that $L$ is quasi-compact and that
\[
 \sigma(L)\cap\{z\in\mathbb C:|z|=\rho(L)\}=\{\lambda\}.
\]
If $\lambda$ is algebraically simple, then $L$ has a spectral gap.
The projection in the spectral-gap decomposition is the Riesz
projection associated with $\lambda$.
\end{theorem}

Quasi-compactness alone does not give the simplicity or uniqueness
of an eigenvalue on the spectral circle. In our application these
additional properties follow from topological exactness.

\subsection{The Perron--Frobenius operator}
\label{subsec:perron-frobenius}

The Perron--Frobenius operator describes the evolution of densities
under the dynamics. We recall its basic properties and refer to
\cite{Baladi_DynamicalZetaFunctions_2018,
Sarig_IntroductionTransferOperator_2020,
Boyarsky_Gora_LawsOfChaos_1997,
Baladi_PositiveTransferOperators_2000} for further discussion.

Let $f:M\to M$ be a $C^1$ local diffeomorphism of the closed
Riemannian manifold $M$. We use its Riemannian volume measure
$\mathrm{vol}$ as reference measure, and write $J_qf>0$ for the
Jacobian introduced above. The Perron--Frobenius operator is
\begin{equation}\label{eq:PF-definition}
 (P_f\varphi)(p)
 =\sum_{f(q)=p}\frac{\varphi(q)}{J_qf}.
\end{equation}
Equivalently, it is characterized by
$f_*(\varphi\,\mathrm{vol})=(P_f\varphi)\,\mathrm{vol}$.
This definition uses a volume measure and is valid also when $M$
is nonorientable.

The operator $P_f$ is positive and bounded on $L^1(\mathrm{vol})$,
with operator norm one. It preserves integrals and satisfies
\begin{equation}\label{eq:PF-duality}
 \int_M(P_f\varphi)w\,d\mathrm{vol}
 =\int_M\varphi(w\circ f)\,d\mathrm{vol}
 \qquad
 (\varphi\in L^1,\ w\in L^\infty).
\end{equation}
Thus the Banach adjoint of $P_f:L^1\to L^1$ is the Koopman
operator $w\mapsto w\circ f$ on $L^\infty$.
Since $M$ is compact and $f$ is a local diffeomorphism, $P_f$
is also bounded on $L^2(\mathrm{vol})$, and its Hilbert-space
adjoint satisfies
\begin{equation}\label{eq:PF-L2-adjoint}
 P_f^*w=w\circ f.
\end{equation}

For a probability density $h$, meaning $h\geq0$ and
$\int_Mh\,d\mathrm{vol}=1$, the identity $P_fh=h$ is equivalent
to invariance of the probability measure $h\,\mathrm{vol}$.
The duality relation~\eqref{eq:PF-duality} also relates the
asymptotic behaviour of $P_f^n$ to decay of correlations.
To apply Tsujii's theorem and the spectral arguments in
Section~\ref{sec:proof-exp-mix}, we study $P_f$ on Sobolev spaces
of positive order.

\subsection{Sobolev spaces on closed manifolds}
\label{subsec:sobolev-spaces}

Let $\mathcal S(\mathbb R^d)$ be the Schwartz space and let
$\mathcal S'(\mathbb R^d)$ be its space of tempered distributions.
For $h\in\mathcal S(\mathbb R^d)$, we use the Fourier transform
\[
 \widehat h(\xi)
 :=\frac{1}{(2\pi)^{d/2}}
   \int_{\mathbb R^d}h(x)e^{-ix\cdot\xi}\,dx,
\]
extended to tempered distributions by duality.
For $\mu>0$, the Sobolev space $H^\mu(\mathbb R^d)$ consists of
the distributions $h$ for which $\widehat h$ is represented by a
function satisfying
\begin{equation}\label{eq:Euclidean-Sobolev-norm}
 \|h\|_{H^\mu(\mathbb R^d)}^2
 :=\int_{\mathbb R^d}(1+|\xi|^2)^\mu
                         |\widehat h(\xi)|^2\,d\xi<\infty.
\end{equation}
By Plancherel's theorem,
$\|h\|_{L^2}\leq\|h\|_{H^\mu}$, so
$H^\mu(\mathbb R^d)\hookrightarrow L^2(\mathbb R^d)$ continuously.

Choose a finite smooth atlas $\{(U_j,\phi_j)\}_{j=1}^N$ for $M$
and a smooth partition of unity $\{\chi_j\}_{j=1}^N$ with
$\operatorname{supp}\chi_j\Subset U_j$.
A distribution $h$ belongs to $H^\mu(M)$ if each
$(\chi_jh)\circ\phi_j^{-1}$, extended by zero outside the chart,
belongs to $H^\mu(\mathbb R^d)$. We use the norm
\[
 \|h\|_{H^\mu(M)}^2
 :=\sum_{j=1}^N
   \| (\chi_jh)\circ\phi_j^{-1}\|_{H^\mu(\mathbb R^d)}^2.
\]
Different choices of atlas and partition of unity give equivalent
norms. Since $M$ is compact, there are continuous inclusions
$H^\mu(M)\hookrightarrow L^2(M)\hookrightarrow L^1(M)$.

We shall also use an equivalent Hilbert norm defined by the
Laplacian. For the fixed smooth Riemannian metric and its induced
volume, let $\Delta\geq0$ be the Laplace--Beltrami operator and set
$\Lambda=(I+\Delta)^{1/2}$. Define
\begin{equation}\label{eq:sobolev-laplacian-norm}
 \|h\|_{H^\mu,\Delta}
 :=\|\Lambda^\mu h\|_{L^2(\mathrm{vol})}.
\end{equation}
The map $\Lambda^\mu$ is an isometric isomorphism from $H^\mu(M)$
with this norm onto $L^2(\mathrm{vol})$.
The exact essential-norm calculation in
Appendix~\ref{sec:essential-radius-VE} uses
\eqref{eq:sobolev-laplacian-norm}. Spectral radii are the same
for this norm and the chart-based norm, by the equivalence of the
two norms.

If $f$ is $C^\infty$, composition with its smooth local inverse
branches and multiplication by the smooth Jacobian weights show
that $P_f$ is bounded on $H^\mu(M)$ for every $\mu>0$.
We shall also use the following standard Sobolev properties
\cite{Taylor_PseudoDifferentialOperators_1981,
Wong_IntroPseudoDiffOps_1999}.

\begin{theorem}[Sobolev embedding]
\label{thm:sobolev_embedding}
If $\mu>d/2$, every element of $H^\mu(\mathbb R^d)$ has a bounded
continuous representative. On a closed $d$-dimensional manifold,
the inclusion $H^\mu(M)\hookrightarrow C^0(M)$ is continuous:
there is $C_\mu>0$ such that
\[
 \|h\|_{C^0(M)}\leq C_\mu\|h\|_{H^\mu(M)}.
\]
\end{theorem}

For $\mu>d/2$, multiplication is also continuous on $H^\mu(M)$:
\begin{equation}\label{eq:Sobolev-algebra}
 \|uv\|_{H^\mu(M)}
 \leq C_\mu\|u\|_{H^\mu(M)}\|v\|_{H^\mu(M)}.
\end{equation}
This algebra property will be used to multiply observables by
the invariant density in the proof of exponential mixing.

\section{Virtually expanding maps}  \label{sec:VE}

We recall Tsujii's notion of virtual expansion \cite{Tsujii_VirtuallyExpandingDynamics_2023}, which measures averaged expansion over the inverse branches rather than imposing expansion on each branch separately. After giving an equivalent geometric description, we derive a sufficient condition in terms of the conorm.

\subsection{Virtually expanding maps after Tsujii}\label{subsec:virtual-expansion-definition}

Let $M$ be a closed smooth Riemannian manifold, and let $f: M \to M$ be a $C^{1}$ endomorphism with a nowhere vanishing Jacobian determinant. We denote by $f^{\dag}$ the induced map on the cotangent bundle $T^*M$, defined by the inverse of the adjoint derivative:
\[
    f^{\dag}(q, \zeta) = \left(f(q), ((D_{q}f)^{*})^{-1}(\zeta)\right),
\]
where $\zeta \in T_q^*M$.

Let $\omega = v\,\mathrm{vol}$ be a reference measure on $M$ with a strictly positive continuous density $v \colon M \to (0, \infty)$. For a $C^1$ local diffeomorphism $f$, its Jacobian with respect to $\omega$ is
\[
    J_x(f, \omega) := J_x f \, \frac{v(f(x))}{v(x)}.
\]
For any $\mu > 0$ and nonzero covector $(p, \eta) \in T^*M$, we define the quantities
\[
    b_\omega^{\mu}((p, \eta) ; f) := \sum_{f^{\dag}(q,\zeta) = (p, \eta)} \frac{(\|\eta\|/\|\zeta\|)^{\mu}}{J_q(f, \omega)}
\]
and
\[
    B_\omega^{\mu}(f) := \sup \big\{ b_\omega^{\mu}((p, \eta) ; f) \,:\, (p, \eta) \in T^*M,\, \eta \neq 0 \big\}.
\]
Throughout, when no reference measure is specified, we take $\omega = \mathrm{vol}$ (corresponding to $v \equiv 1$) and omit $\omega$ from the notation, writing simply $J_q f$, $b^{\mu}((p, \eta) ; f)$, and $B^{\mu}(f)$. When a different measure $\omega$ is used, it is indicated explicitly by the subscript.

It is straightforward to verify that $B_\omega^\mu$ is submultiplicative under composition. That is, for any pair of $C^1$ local diffeomorphisms $f,g : M \to M$, we have \[B_\omega^\mu(f \circ g) \leq B_\omega^\mu(f) B_\omega^\mu(g).\] Consequently, the sequence $(B_\omega^\mu(f^n))_{n \ge 1}$ is submultiplicative, which ensures that the following limit, denoted by $B_{*,\omega}^\mu(f)$ (or simply $B_*^\mu(f)$ when $\omega = \mathrm{vol}$), exists and is equal to the infimum:
\[
    B_{*,\omega}^\mu(f) := \lim_{n \to \infty} \left( B_\omega^{\mu}(f^n) \right)^{\frac{1}{n}} = \inf_{n \ge 1} \left( B_\omega^{\mu}(f^n) \right)^{\frac{1}{n}}.
\]

Although the finite-time quantities $b_\omega^\mu$ and $B_\omega^\mu$ depend on the choice of both the reference measure $\omega$ and the Riemannian metric on $M$, the asymptotic limit $B_{*,\omega}^\mu(f)$ does not. Indeed, since $M$ is compact and $v$ is strictly positive and continuous, the constant $C := \max_M v / \min_M v$ is finite, and the relation between the Jacobians gives, for every $n \ge 1$,
\[
    C^{-1} B^\mu(f^n) \le B_\omega^\mu(f^n) \le C B^\mu(f^n).
\]
Passing to the limit yields $B_{*,\omega}^\mu(f) = B_*^\mu(f)$. Similarly, any two metrics on a compact manifold are uniformly comparable up to a constant, and the effect of these constants vanishes in the limit. Thus, the asymptotic quantity $B_{*,\omega}^\mu(f)$ and therefore the resulting notion of virtual expansion is completely independent of the choice of strictly positive continuous reference density or Riemannian metric. We use this invariant limit to define the virtually expanding property.

\begin{definition}[Virtually expanding maps]
    For $\mu > 0$, a $C^{1}$ local diffeomorphism $f: M \to M$ is called $\mu$-virtually expanding if $B^{2\mu}_*(f) < 1$ (equivalently, if $B_{*,\omega}^{2\mu}(f) < 1$ for any reference measure $\omega$ with strictly positive continuous density). 
    We denote the set of $\mu$-virtually expanding maps on $M$ by $\mathcal{VE}^{\mu}(M)$. Finally, $f$ is called virtually expanding if $f \in \mathcal{VE}(M) := \bigcup_{\mu>0} \mathcal{VE}^{\mu}(M)$.
\end{definition}

For a fixed metric, $f \in \mathcal{VE}^\mu(M)$ if and only if $B^{2\mu}(f^n) < 1$ for some integer $n \ge 1$. Since this constitutes an open condition in the $C^1$-topology, $\mathcal{VE}^{\mu}(M)$ is open in the space of $C^{1}$-endomorphisms, which immediately implies that $\mathcal{VE}(M)$ is also open. Finally, the virtually expanding property is preserved under $C^1$-conjugacy, as demonstrated below.

\begin{lemma}\label{lem:conj-B-mu}
    Let $f$ and $g$ be $C^1$-conjugate local diffeomorphisms. Then $f \in \mathcal{VE}^\mu(M)$ if and only if $g \in \mathcal{VE}^\mu(M)$. In particular, $f$ is virtually expanding if and only if $g$ is virtually expanding. 
\end{lemma}

\begin{proof}
    Suppose $f \in \mathcal{VE}^\mu(M)$. By definition, there exists a constant $\beta \in (0,1)$ such that $B^{2\mu}(f^k) < \beta^k$ for all sufficiently large $k \in \mathbb{N}$. Since $f$ and $g$ are $C^1$-conjugate, there exists a $C^1$ diffeomorphism $h \colon M \to M$ satisfying $g = h \circ f \circ h^{-1}$. Iterating this relation yields $g^k = h \circ f^k \circ h^{-1}$. By applying the submultiplicativity of $B^{2\mu}$, we obtain for sufficiently large $k$:
    \[
        B^{2\mu}(g^k) \leq B^{2\mu}(h) B^{2\mu}(f^k) B^{2\mu}(h^{-1}) < B^{2\mu}(h) B^{2\mu}(h^{-1}) \beta^k.
    \]
    Because $B^{2\mu}(h)$ and $B^{2\mu}(h^{-1})$ are positive constants independent of $k$, and $\beta < 1$, taking $k$-th roots and the limit gives $B^{2\mu}_*(g) \leq \beta < 1$.
    This proves that $g \in \mathcal{VE}^\mu(M)$. The converse follows immediately by symmetry.
\end{proof}

\subsection{An equivalent geometric definition}
The metric identifies a covector $\eta\ne0$ at $p$ with a tangent vector $v_\eta$. Write $v=v_\eta/\|v_\eta\|$. For a preimage $q$ of $p$, put $E_f(q)=D_qf(T_q^1M)$. The half-length of its orthogonal projection onto $\mathbb R v$ is
\[
 \sup_{\|w\|=1}|\langle D_q f(w),v\rangle|
   =\frac{\|(D_qf)^*\eta\|}{\|\eta\|}.
\]
This identity gives the following expression for $B^\mu$.

\begin{figure}
    \centering
    \includegraphics[width=0.8\linewidth]{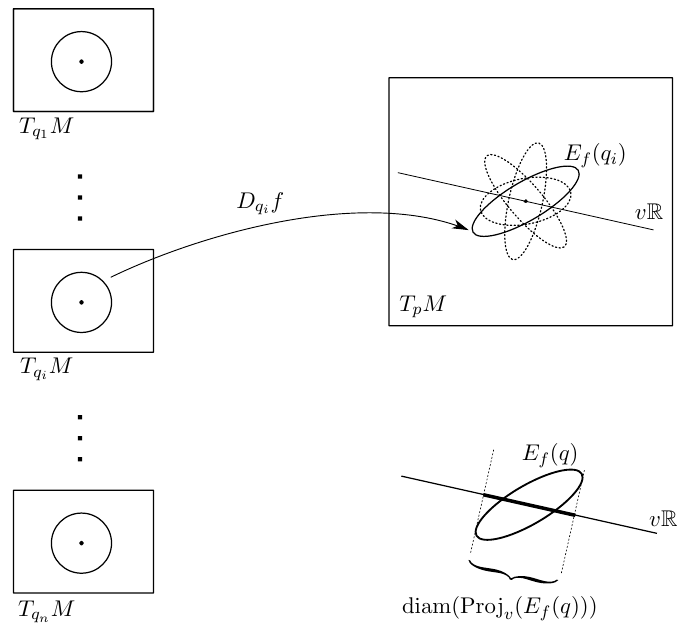}
    \caption{Geometric interpretation of virtual expansion.}
    \label{fig:geometricVE}
\end{figure}

\begin{lemma}\label{lem:B-mu-geometric} 
If we denote the image of $T^1_qM$ under $D_qf$ by $E_f(q)\subset T_{f(q)}M$, then 
\begin{equation}
       B^{\mu}(f)
  =\sup\limits_{(p,v)\in T^{1}M}
  \sum\limits_{f(q)=p}
  \dfrac{2^\mu}{J_q f\big(\diam({\mathrm{Proj}}_v(E_f(q)))\big)^{\mu}}.   \label{equ:B-mu-geometric}
\end{equation}
\end{lemma}

Thus $B^{2\mu}(f)<1$ means that, in every unit direction at every image point, the inverse-Jacobian-weighted sum of the inverse $2\mu$-powers of the projected half-lengths is uniformly less than one. The ellipsoids from distinct preimages can coincide. Figure~\ref{fig:geometricVE} illustrates the projections.

\subsection{A sufficient condition for virtual expansion}\label{subsec:conorm-criterion}

We now give a sufficient condition that uses the smallest singular value at each preimage. Let $f:M\to M$ be a $C^{1}$ endomorphism with nonvanishing Jacobian determinant, and let $\omega = v\,\mathrm{vol}$ be a reference measure with a strictly positive continuous density $v \colon M \to (0, \infty)$. For $\mu > 0$ and $p \in M$, define
\[
    c_\omega^\mu(p;f) := \sum_{f(q)=p} \frac{1}{J_q(f,\omega)\,\bigl(\mathbf{m}(D_q f)\bigr)^\mu},
\]
where $\mathbf{m}(A)$ denotes the conorm of the linear map $A$, and define the global quantity
\[
    \mathbf c_\omega^\mu(f) := \sup \{ c_\omega^\mu(p;f) \,:\, p \in M \}.
\]
As before, when no reference measure is specified, we take $\omega = \mathrm{vol}$ and omit $\omega$ from the notation, writing simply $c^\mu(p;f)$ and $\mathbf c^\mu(f)$, whereas a subscript $\omega$ indicates the weighted quantities.

As in the case of $B_\omega^\mu$, the function $\mathbf c_\omega^\mu$ behaves well under composition. Indeed, for any local diffeomorphisms $f,g:M\to M$ we have
\[
    \mathbf c_\omega^\mu(f\circ g) \le \mathbf c_\omega^\mu(f)\,\mathbf c_\omega^\mu(g).
\]
Hence, the sequence $(\mathbf c_\omega^\mu(f^n))_{n\ge1}$ is submultiplicative. By the standard subadditive argument, the following limit exists and coincides with the corresponding infimum:
\[
    \mathbf c_{*,\omega}^\mu(f) := \lim_{n\to\infty}\left(\mathbf c_\omega^\mu(f^n)\right)^{\frac1n} = \inf_{n\ge1}\left(\mathbf c_\omega^\mu(f^n)\right)^{\frac1n}.
\]
Just as for $B_{*,\omega}^\mu$, this asymptotic limit is independent of the choice of reference measure $\omega$ (as well as the Riemannian metric). Indeed, with the same constant $C := \max_M v / \min_M v$ as above, we have $C^{-1}\mathbf c^\mu(f^n) \le \mathbf c_\omega^\mu(f^n) \le C\mathbf c^\mu(f^n)$ for every $n \ge 1$, so passing to the limit yields $\mathbf c_{*,\omega}^\mu(f) = \mathbf c_*^\mu(f)$. Consequently, the asymptotic rate $\mathbf c_*^\mu(f)$ represents the exact same measure-independent quantity across all admissible reference measures.

The same conjugacy argument as in Lemma~\ref{lem:conj-B-mu}, using the submultiplicativity of $\mathbf c^\mu$, gives the following result.

\begin{lemma}\label{lem:conj-C-mu}
    Let $f$ and $g$ be $C^1$-conjugate local diffeomorphisms. Then $\mathbf c_*^\mu(f)<1$ if and only if $\mathbf c_*^\mu(g)<1$.
\end{lemma}

For any reference measure $\omega$, the shortest semiaxis of $E_f(q)$ has length $\mathbf{m}(D_qf)$, so every projected diameter is at least $2\mathbf{m}(D_qf)$. It follows that
\begin{equation}\label{eq:B-mu-vs-C-mu}
    B_\omega^{\mu}(f) \leq \sup_{p\in M}\sum_{f(q)=p}\frac{2^\mu}{J_q(f,\omega)\left(2 \mathbf{m}(D_{q} f)\right)^{\mu}} = \mathbf c_\omega^\mu(f),
\end{equation}
which reduces to $B^\mu(f) \le \mathbf c^\mu(f)$ when $\omega = \mathrm{vol}$. Applying this estimate to iterates and passing to the limit yields the following criterion.

\begin{corollary}\label{cor:C_mu-and-VE}
    For every $C^1$ local diffeomorphism $f:M\to M$ and every $\mu>0$, one has $B_*^\mu(f)\leq \mathbf c_*^\mu(f)$. In particular, if for some $k\in \mathbb{N}$ and some reference measure $\omega$, we have $\mathbf c_\omega^\mu(f^k)<1$, then $f\in \mathcal{VE}^{\mu/2}(M)$.
\end{corollary}

\section{The elementary perturbations}\label{sec:elementary-perturbations}

In this section, we replace one linear map by another inside a small ball while controlling the norm, conorm and Jacobian throughout the transition. In Section~\ref{sec:construction-VE} the inner derivative creates the saddle, while the conorm and Jacobian bounds control its contribution to the inverse-branch sum. When the reference map has a dominated splitting, the path must also preserve its cones.

\begin{lemma}\label{lem:path-realization}
Let $P:[0,1]\to\mathrm{GL}(d,\mathbb R)$ be a smooth path with
$P_0=B$ and $P_1=A$.
Given $r,\varepsilon>0$, there exist $0<\delta<r$ and a
$C^\infty$-diffeomorphism $F:\mathbb R^d\to\mathbb R^d$ such that
\[
 F(x)=
 \begin{cases}
  Bx, & |x|\le\delta,\\
  Ax, & |x|\ge r.
 \end{cases}
\]
Moreover, there is a smooth nondecreasing cutoff
$\varphi:[0,\infty)\to[0,1]$, with $\varphi=0$ on $[0,\delta]$
and $\varphi=1$ on $[r,\infty)$, such that
\[
 \sup_{x\in\mathbb R^d}
 \bigl\|D_xF-P_{\varphi(|x|)}\bigr\|<\varepsilon
\]
and, for every $x\in\mathbb R^d$,
\begin{itemize}
    \item[(i)] $ \|D_xF\|
<\max_{t\in[0,1]}\|P_t\|+\varepsilon,$
\item[(ii)] ${\conorm}(D_xF)
>\min_{t\in[0,1]}\conorm(P_t)-\varepsilon,$
\item[(iii)] $\bigl|\,|\det D_xF|-|\det P_{\varphi(|x|)}|\,\bigr|
  <\varepsilon$

\end{itemize}
\end{lemma}

\begin{proof}
Let $K:=\max_{t\in[0,1]}\|P'_t\|$.
We first claim that, for every $\eta>0$, one can choose
$0<\delta<r$ and a smooth nondecreasing function
$\varphi:[0,\infty)\to[0,1]$ such that
\[
 \varphi=0 \quad\text{on }[0,\delta],
 \qquad
 \varphi=1 \quad\text{on }[r,\infty),
 \qquad
 \sup_{s>0}s|\varphi'(s)|<\eta.
\]

To prove the claim, fix a smooth nondecreasing function
$\rho:\mathbb R\to[0,1]$ such that $\rho(t)=0$ for $t\le0$
and $\rho(t)=1$ for $t\ge1$, and set
$C_\rho:=\sup_{t\in\mathbb R}|\rho'(t)|$.
For $0<\delta<r$, define
\[
 \varphi(s)=
 \begin{cases}
  0, & s=0,\\[2mm]
  \displaystyle
  \rho\!\left(
    \frac{\log(s/\delta)}{\log(r/\delta)}
  \right), & s>0.
 \end{cases}
\]
If $0<s\le\delta$, then the argument of $\rho$ is nonpositive,
so $\varphi(s)=0$. If $s\ge r$, then that argument is at least
one, so $\varphi(s)=1$.
The function $\varphi$ is nondecreasing and smooth for $s>0$,
including at $s=\delta$ and $s=r$, since it is a composition
of smooth functions there. It is also smooth at $s=0$,
because it is identically zero on a neighborhood of zero
in $[0,\infty)$.
For $s>0$, the chain rule gives
\[
 \varphi'(s)
 =
 \rho'\!\left(
   \frac{\log(s/\delta)}{\log(r/\delta)}
 \right)
 \frac{1}{s\log(r/\delta)}.
\]
Consequently,
\[
 \sup_{s>0}s|\varphi'(s)|
 \le \frac{C_\rho}{\log(r/\delta)}.
\]
Since $\log(r/\delta)\to+\infty$ as $\delta\to0$, choosing
$\delta>0$ sufficiently small makes the right-hand side
smaller than $\eta$. This proves the claim.

We next choose $\eta$ so that the same construction gives
all the required estimates.
The map $Q\mapsto|\det Q|$ is uniformly continuous on the
compact set
\[
 \big\{
 Q\in M_d(\mathbb{R}):
 \|Q\|\le 1+\max_{t\in[0,1]}\|P_t\|
 \big\}.
\]
Hence there exists $\alpha\in(0,1)$ such that, for every
$t\in[0,1]$ and every $Q\in M_d(\mathbb{R})$,
\[
 \|Q-P_t\|<\alpha
 \quad\Longrightarrow\quad
 \bigl|\,|\det Q|-|\det P_t|\,\bigr|<\varepsilon.
\]
Also, since $P_t$ is invertible for every $t\in [0,1]$ and $[0,1]$
is compact and therefore
\( \min_{t\in[0,1]}\conorm(P_t)>0.
\)
Choose $\eta>0$ sufficiently small that
\[
 K\eta<
 \min\big\{
   \varepsilon,\,
   \alpha,\,
   \frac12\min_{t\in[0,1]}
     \conorm(P_t)
 \big\},
\]
and choose $\delta$ and $\varphi$ using the claim above.
Now define
\[
 F(x):=P_{\varphi(|x|)}x.
\]
By the  properties of $\varphi$, we have $F(x)=Bx$
for $|x|\le\delta$ and $F(x)=Ax$ for $|x|\ge r$.
The map $F$ is smooth away from the origin, and it is smooth
at the origin because it agrees with the linear map $B$
on a neighborhood of zero.

For $x\ne0$, regarding $x$ as a column vector,
differentiation gives
\[
 D_xF
 =
 P_{\varphi(|x|)}
 +
 \varphi'(|x|)\,
 P'_{\varphi(|x|)}
 \frac{xx^\top}{|x|}.
\]
Since
\(
 \left\|\frac{xx^\top}{|x|}\right\|=|x|,
\)
we obtain
\[
 \bigl\|D_xF-P_{\varphi(|x|)}\bigr\|
 \le K\,|x|\,|\varphi'(|x|)|
 \le K\eta.
\]
At $x=0$, we have $D_0F=B=P_{\varphi(0)}$, so the same
bound holds there. Therefore,
\[
 \sup_{x\in\mathbb R^d}
 \bigl\|D_xF-P_{\varphi(|x|)}\bigr\|
 \le K\eta<\varepsilon.
\]

The triangle inequality now yields
\[
 \|D_xF\|
 \le \|P_{\varphi(|x|)}\|+K\eta
 \le \max_{t\in[0,1]}\|P_t\|+K\eta
 < \max_{t\in[0,1]}\|P_t\|+\varepsilon.
\]
Similarly, for every unit vector $v$,
\[
 |D_xFv|
 \ge |P_{\varphi(|x|)}v|-K\eta.
\]
Taking the infimum over all unit vectors gives
\[
 \begin{aligned}
 \conorm(D_xF)
 \ge \conorm(P_{\varphi(|x|)})-K\eta> \min_{t\in[0,1]}\conorm(P_t)-\varepsilon.
 \end{aligned}
\]
Finally, since
$\|D_xF-P_{\varphi(|x|)}\|\le K\eta<\alpha$,
the choice of $\alpha$ gives
\[
 \bigl|\,|\det D_xF|-|\det P_{\varphi(|x|)}|\,\bigr|
 <\varepsilon.
\]

It remains to prove that $F$ is a global diffeomorphism.
Our choice of $\eta$ also ensures that
\[
 \conorm(D_xF)
 \ge \min_{t\in[0,1]}\conorm(P_t)-K\eta
 > \frac12\min_{t\in[0,1]}\conorm(P_t)
 >0.
\]
Thus $D_xF$ is invertible at every point, and the inverse
function theorem shows that $F$ is a local diffeomorphism.
Moreover, for $|x|\ge r$,
\[
 |F(x)|=|Ax|
 \ge \conorm(A)\,|x|.
\]
Since $\conorm(A)>0$, it follows that
$|F(x)|\to\infty$ as $|x|\to\infty$, so $F$ is proper.
As a local diffeomorphism, $F$ is an open map; as a proper
continuous map between Euclidean spaces, it is a closed map.
Its image is therefore nonempty, open, and closed in the
connected space $\mathbb R^d$, and hence $F$ is surjective.

A proper surjective local diffeomorphism is a covering map.
Since the target $\mathbb R^d$ is simply connected and the
domain $\mathbb R^d$ is connected, this covering has one sheet.
Thus $F$ is bijective, and its local smooth inverses give
a global smooth inverse. Therefore $F$ is a
$C^\infty$-diffeomorphism.
\end{proof}

\begin{lemma}\label{lem:linear-surgery}
Let $A,B\in\mathrm{GL}(d,\mathbb R)$ have determinants of the same sign. {There is a smooth path from $B$ to $A$ such that}
\[
 \min_t \conorm(P_t)=\min\{\conorm(A),\conorm(B)\},\qquad
 \max_t\|P_t\|=\max\{\|A\|,\|B\|\},
\]
{and $|\det P_t|$ stays between its two endpoint values. In particular, if $\det A=\det B$, the signed determinant is constant. The surgery of Lemma~\ref{lem:path-realization}  satisfies the corresponding endpoint bounds up to any prescribed error.}
\end{lemma}
  
\begin{proof}
Write $A=Q_AS_A$ and $B=Q_BS_B$ in polar form. The orthogonal factors lie in the same component of $O(d)$, so choose a smooth path $Q_t$ from $Q_B$ to $Q_A$. Put
\[
 P_t=Q_t\exp\big((1-t)\log S_B+t\log S_A\big).
\]
The Rayleigh quotient of $(1-t)\log S_B+t\log S_A$ on a unit vector is bounded below by the smaller endpoint minimum eigenvalue and above by the larger endpoint maximum eigenvalue. Exponentiation yields the stated conorm and norm bounds. Taking the trace of the exponent gives
$|\det P_t|=|\det B|^{1-t}|\det A|^t$.
\end{proof}

\subsection{Cone conditions and dominated splittings}\label{subsec:preserving-domination}
We record how a strict cone inclusion along the matrix path passes to the local perturbation.
Fix a splitting $\mathbb R^d=E\oplus G$. For $\alpha>0$ let
\[
 \mathcal C_\alpha(G)=
 \{v_E+v_G:\ |v_E|\le\alpha |v_G|\},
\]
and define $\mathcal C_\alpha(E)$ by interchanging $E$ and $G$.

\begin{proposition}[Cone-preserving surgery]\label{prop:dominated-surgery}
{Suppose the path of Lemma~\ref{lem:path-realization} satisfies
$P_t\mathcal C_\alpha(G)\subset\mathcal C_{\theta\alpha}(G)$ for all $t$, where $0<\theta<1$. For any $\theta<\theta'<1$ the surgery can be chosen so that}
\[
 D_xF\,\mathcal C_\alpha(G)\subset\mathcal C_{\theta'\alpha}(G)
 \qquad(x\in\mathbb R^d).
\]
{The same assertion holds for prescribed inverse cone inclusions and for any finite collection of such conditions. If the path also satisfies
$P_t^{-1}\mathcal C_\alpha(E)\subset\mathcal C_{\theta\alpha}(E)$, then $F$ has a dominated splitting of slow dimension $\dim E$, with its bundles in the respective cones.}
\end{proposition}
  
\begin{proof}
On the compact set $[0,1]\times(\mathcal C_\alpha(G)\cap S^{d-1})$, the continuous function
\[
 (t,v)\longmapsto\theta'\alpha|\pi_G P_tv|-|\pi_E P_tv|
\]
has a positive minimum. Indeed, $\pi_G P_tv\ne0$ on this set. Thus any sufficiently small perturbation of the path satisfies the desired inclusion. Inversion is uniformly continuous near the compact path, so the same proof applies to the inverse conditions. For finitely many conditions take the smallest tolerance and apply Lemma~\ref{lem:path-realization}.

For the last assertion, the closure of $\{D_xF:x\in\mathbb R^d\}$ is a compact subset of $\mathrm{GL}(d,\mathbb R)$. The strict cone criterion for compact matrix families gives uniform domination along its two-sided derivative sequences \cite[Theorem B]{BochiGourmelon}. Indeed the projective fast cone contains $\mathbb P(G)$, avoids $\mathbb P(E)$ and maps strictly into its interior. The fast planes are obtained from the nested forward images along the past. Applying the criterion to the inverse family gives slow planes in the opposite cones. Uniform domination gives continuity on the space of sequences, hence along the orbits of $F$. In particular, if the starting apertures can be taken arbitrarily small, the resulting bundles can be taken uniformly arbitrarily close to $E$ and $G$.
\end{proof}

{There is also a useful conclusion without any cone assumption. If every $P_t$ preserves each member $E_i$ of a finite family of subspaces, the angles $\angle(D_xF(E_i),E_i)$ can all be made smaller than any prescribed $\beta>0$. Indeed, $D_xF$ is uniformly close to $P_{\varphi(|x|)}$ and $\min_t \conorm(P_t|_{E_i})>0$. This controls the image of each subspace at one step.}

\subsection{Local surgery on a manifold}
{One may insert a Euclidean surgery by first flattening the reference map. In charts centred at $p$ and $F(p)$ write $F(x)=Ax+R(x)$, where $R(x)=o(|x|)$ and $DR(x)=o(1)$. Replace $R(x)$ by $(1-u\chi(x/r))R(x)$, $0\le u\le1$, where $\chi$ is one near zero and supported in the unit ball. The derivative of the change is bounded by $$\sup_{|x|\le r}\|DR(x)\|+C\sup_{|x|\le r}|R(x)|/r=o(1).$$ This gives an isotopy to a map equal to $A$ on a smaller ball. Insert Lemma~\ref{lem:path-realization} there. The path $x\mapsto P_{1-u+u\varphi(|x|)}x$ gives the insertion isotopy by the same derivative bound. The two maps agree on a collar and the image stays in the target chart if $r$ is small.}

In the constructions below we use precomposition. This controls the Jacobian relative to a fixed density and identifies the inverse branches of the modified map.

\begin{lemma}[Intrinsic localized precomposition]\label{lem:local-precomposition}
Let $F:M\to M$ be a $C^\infty$ local diffeomorphism, let $p\in M$, and represent
$D_pF$ by a matrix $A$ (using orthonormal bases in $T_pM$ and $T_{F(p)}M$).
Suppose that $P_u$ is a $C^\infty$ path from $A$ to $B$ with
$\det P_u=\det A$. Given a $C^\infty$ positive density $\omega$, a
neighbourhood $U$ of $p$, and $\varepsilon>0$, there is a $C^\infty$
diffeomorphism $h$, supported in $U$ and isotopic to the identity, such that
\[
 h(p)=p,\qquad D_p(F\circ h)=B,\qquad
 |J_x(h,\omega)-1|<\varepsilon\qquad(x\in M).
\]
On the support, $D(F\circ h)$ can be made uniformly
$\varepsilon$-close to the path $P_u$, in local trivializations.
The support and the $C^0$ distance from $F\circ h$ to $F$ can be made
arbitrarily small.
{The same conclusions hold at finitely many points with disjoint supports. Strict cone conditions along the frozen path persist, by compactness and continuity, when the support and derivative error are sufficiently small.}
\end{lemma}

\begin{proof}
In source coordinates centred at $p$ put $R_u=A^{-1}P_u$. Then $R_0=I$ and
$\det R_u=1$. Choose a smooth radial cutoff $\chi$ which is one near
zero and zero outside a ball of radius $r$, and define
\[
 h(x)=R_{\chi(|x|)}x.
\]
The cutoff can be chosen with $\sup_{\rho>0}\rho|\chi'(\rho)|$ as
small as desired: use a fixed smooth cutoff of
$\log(\rho/\delta)/\log(r/\delta)$ and let $\delta/r$ tend to zero.
For $x\ne0$,
\[
 D_xh=R_{\chi(|x|)}
   +R'_{\chi(|x|)}
       \left(\chi'(|x|)\frac{xx^\top}{|x|}\right).
\]
Thus $D_xh$ is uniformly close to $R_{\chi(|x|)}$.
The positive minimum conorm of this compact path implies that $h$ is
a local diffeomorphism. Extended by the identity on $\mathbb R^d$,
it is proper, hence a global diffeomorphism. It therefore maps its
support ball onto itself. Replacing $\chi$ by $v\chi$, $0\leq v\leq1$,
gives an isotopy through diffeomorphisms, with the same derivative
control.

Write $\omega=w(x)|dx|$ in the chart at $p$. Then
\[
 J_x(h,\omega)=|\det D_xh|\frac{w(h(x))}{w(x)}.
\]
First make the derivative error small, and then shrink $r$. The first
factor is close to one because $\det R_u=1$, and the second is close
to one by continuity and positivity of $w$. Also,
$D(F\circ h)_x=DF_{h(x)}D_xh$ is uniformly close to
$AR_{\chi(|x|)}=P_{\chi(|x|)}$. The coordinate metrics converge to
the prescribed source and target metrics as $r$ decreases.
Finally, $\sup_x d(h(x),x)\leq C r$, where $C$ depends only on the
path. This proves the $C^0$ assertion.

For finitely many points, compose the diffeomorphisms constructed in pairwise disjoint balls.
Each ball is preserved by its own modification, and at each point
only one modification acts. The errors therefore do not accumulate
at a single point.
\end{proof}

\section{Construction of virtually expanding endomorphisms}\label{sec:construction-VE}

We construct two $C^1$-open sets in the isotopy class of a given uniformly expanding map. The first construction preserves a prescribed dominated splitting and creates a saddle fixed point. The second creates a saddle and excludes domination of every index. Both constructions give robust topological exactness.

\begin{theorem}\label{thm:main:VE-mix-domination}
Let $M$ be a closed connected manifold of dimension $d\ge2$ and let $f_0:M\to M$ be a $C^1$ uniformly expanding endomorphism with a dominated splitting of index $k\in \{1,\ldots,d-1\}$. For every $\mu>0$ there is a $C^\infty$ endomorphism $f$, isotopic to $f_0$, such that a $C^1$ neighbourhood
of $f$ consists of $\mu$-virtually expanding, topologically exact maps with a dominated splitting of index $k$. The map $f$
has a hyperbolic saddle fixed point of stable index $k$.
\end{theorem}

\begin{theorem} \label{thm:main:VE-mix-NOdomination}
Let $f_0$ be a $C^1$ uniformly expanding endomorphism of a closed connected manifold $M$ of dimension $d\ge2$. For every $\mu>0$ there is a $C^\infty$ endomorphism $f$
isotopic to $f_0$ such that every map in a sufficiently small $C^1$ neighbourhood of $f$ is $\mu$-virtually expanding and
topologically exact, has a hyperbolic saddle fixed point, and admits no dominated splitting.
\end{theorem}

In both theorems, the map $f_0$ is only assumed to be $C^1$.
We first approximate it in the $C^1$ topology by a $C^\infty$ uniformly
expanding map, denoted by $F$. Expansion and, when present, domination persist under small $C^1$ perturbations. For $F$ sufficiently $C^1$-close to $f_0$, pointwise short-geodesic interpolation gives a path from $f_0$ to $F$ which stays $C^1$-close to $f_0$. Its derivatives are therefore invertible throughout. The same argument applies to the preliminary perturbations below, and all subsequent precompositions are by diffeomorphisms isotopic to the identity.
The construction without domination uses two periodic orbits.
A second fixed point need not exist, so we use a periodic orbit
whose first return preserves orientation.

\begin{lemma}\label{lem:periodic-points}
Let $F$ be a uniformly expanding local diffeomorphism of a closed
connected manifold $M$. Then $F$ has a fixed point and periodic
points $q$ of arbitrarily large least period $k$ such that
$\det D_qF^k>0$.
\end{lemma}

\begin{proof}
Work in an adapted metric with $\conorm(DF)>a>1$ and write
$D=|\deg(F)|\geq2$. A lift of $F$ to the universal cover is a
diffeomorphism whose inverse is a contraction in the complete
lifted metric. Its fixed point projects to a fixed point of $F$.

A finite cover of $M$ by simply connected convex balls gives
$\#\operatorname{Fix}(F^j)\leq CD^j$ for some $C>0$ and all
$j\geq1$, since each inverse branch of $F^j$ on such a ball
has at most one fixed point.

Let $\widehat F$ be the canonical lift of $F$ to the orientation
double cover. Its square preserves each connected component.
The restriction $H=\widehat F^2|_X$ to any such component $X$
is an expanding covering of degree $D^2$, hence topologically
exact. Choose a small closed convex ball $K\subset X$ centered
at $z$ and a nonempty open set $V\Subset\operatorname{int}K$.
Fix $m$ such that $H^m(V)=X$.

For $n>m$, exactness gives at least $D^{2(n-m)}$ distinct inverse
branches of $H^n$ on $K$ sending $z$ into $V$. Since these branches
are $a^{-2n}$-Lipschitz, for sufficiently large $n$ each maps $K$
into itself and has a fixed point. Projecting these distinct
fixed points to $M$ gives at least $\frac12 D^{2(n-m)}$ points
$q$ satisfying $F^{2n}(q)=q$ and $\det D_qF^{2n}>0$.

Since every proper divisor of $2n$ is at most $n$, the number
of fixed points of $F^{2n}$ with least period smaller than $2n$
is at most
\[
 \sum_{j=1}^{n}\#\operatorname{Fix}(F^j)
 \leq C\sum_{j=1}^{n}D^j=O(D^n).
\]
Since $D\geq2$, for every sufficiently large $n$ there remains
a point of least period $2n$ with positive return determinant.
\end{proof}

\subsection{Parameters for the local surgery}\label{sec:common-surgery}

{Fix the $C^\infty$ expanding reference map $F$ after the preliminary perturbations for the relevant construction. We use its adapted metric, its invariant density $\omega$ and the bound $\tau<1$ in \eqref{eq:normalized-weights}. Lemma~\ref{lem:local-precomposition} will be applied near the selected periodic points. The density $\omega$ is fixed when we perturb $F$.}

\medskip
\noindent\textbf{Choice of the parameters.}
Fix $a>1$ below the conorm of $DF$ and of the paths used away from the saddle. Since $\tau+(1-\tau)a^{-2\mu}<1$, choose $0<\ell<1$ close to one and $\varepsilon>0$ small enough that
\begin{equation}\label{eq:common-theta}
 \Theta_\mu:=\frac{\tau\ell^{-2\mu}+(1-\tau)a^{-2\mu}}{1-\varepsilon}<1 .
\end{equation}
Put $\mu_*=\max\{\mu,d/2+1\}$. The same choice can be made with $\Theta_{\mu_*}<1$, since there are only two inequalities. The second order is used in Section~\ref{sec:proof-exp-mix}. Fix a constant $\overline{\Theta}$ so that $\max\{\Theta_\mu,\Theta_{\mu_*}\}<\overline{\Theta}<1$.

Choose concentric balls $U_0\Subset W$ about $p$ such that $F|_W$ is injective and $\overline W$ misses every other selected orbit point. Place the saddle surgery in $U_0$ and any other surgeries outside $\overline W$. Each support ball is preserved by its own modification, hence $h(W)=W$. The saddle path will have conorm at least $t$ for some $t\in(\ell,1)$. After fixing the derivative errors we may still shrink the supports as required in Section~\ref{sec:top-mix}.

\subsection{Endomorphisms with a dominated splitting}\label{sec:endo-VE+dominated}

We first prepare cone fields over the manifold, allowing the fast bundle to depend on the prehistory.

\begin{lemma}
\label{lem:dominated-preparation}
Suppose that a $C^\infty$ uniformly expanding map $F$ has a dominated splitting of
index $k$, and let $p$ be a fixed point.
After a $C^\infty$ perturbation $\widetilde F$ of $F$, arbitrarily small in $C^1$ and fixing $p$, there are
a smooth Riemannian metric and continuous fast and slow cone fields
over $M$ such that:
\begin{enumerate}
\item $\widetilde F$ is expanding in the smooth metric;
\item $D\widetilde F$ strictly preserves the fast cones, and its inverse
strictly preserves the slow cones;
\item at $p$, the matrix
$A=D_p\widetilde F=\operatorname{diag}(A_1,A_2)$, with $\dim A_1=k$,
is normal both in the smooth metric and in the auxiliary inner
product defining the cones.
\end{enumerate}
The real one-dimensional and complex two-dimensional spectral blocks
of $A$ are orthogonal for both inner products. Consequently, a
block-diagonal path which decreases each slow spectral modulus,
increases the fast moduli by a common factor, and keeps the block
rotations fixed preserves the same strict cone inclusions at $p$.
\end{lemma}

\begin{proof}
Real matrices with simple spectrum over $\mathbb C$ are dense. {To realize a nearby matrix $A'$ at $p$, add $\chi(x)(A'-D_pF)x$ to the coordinate expression of $F$, with a fixed smooth cutoff equal to one near $p$. This fixes $p$ and costs $O(\|A'-D_pF\|)$ in $C^1$.} Denote the perturbed map by $\widetilde F$ and write $A=D_p\widetilde F$, choosing the perturbation so that $A$ has simple spectrum over $\mathbb C$.
Expansion and domination persist under this perturbation.
Let $E(p)\oplus G_p$ be the slow and fast spectral splitting of $A$.
Choose a smooth initial metric $\mathfrak g_0$ which, at $p$, makes
the real spectral blocks orthogonal and represents each complex
block by a scalar multiple of a rotation.

For $1<\lambda_0$ smaller than the uniform expansion rate, choose
$N_0$ so large that $\conorm(D\widetilde F^{N_0})>\lambda_0^{N_0}$ in the initial
metric, and put
\[
 \mathfrak g=\sum_{j=0}^{N_0-1}
       \lambda_0^{-2j}(\widetilde F^j)^*\mathfrak g_0.
\]
The identity
\[
 \widetilde F^*\mathfrak g-\lambda_0^2\mathfrak g
 =\lambda_0^{2-2N_0}(\widetilde F^{N_0})^*\mathfrak g_0
       -\lambda_0^2\mathfrak g_0
\]
shows that $\widetilde F$ expands this smooth metric by more than $\lambda_0$.
At the fixed point, every summand is scalar on each original
spectral block. Thus $A$ remains normal in $\mathfrak g_p$.

We now construct the auxiliary metric for the cones. The slow
bundle $E$ of a dominated splitting depends only on the forward
orbit and therefore descends to a continuous invariant bundle over
$M$; see~\cite[Remark~2.11]{LIZANA_POTRIE_PUJALS_RANTER_2024}.
Write $A_E=D\widetilde F|_E$, and let $C$ be the induced cocycle on
$Q=TM/E$. Use on $E$ and $Q$ the restriction and quotient of
$\mathfrak g_0$. Uniform transversality of the original splitting
gives constants $K>0$ and $0<\rho<1$ such that
\begin{equation}\label{eq:quotient-domination}
 \frac{\|A_E^n(x)\|}{\conorm(C^n(x))}\leq K\rho^n.
\end{equation}
Indeed, projection from the fast bundle to $Q$ and its inverse have
uniformly bounded norms, and conjugate the corresponding cocycles.

Put $a_n(x)=\log\|A_E^n(x)\|$ and $c_n(x)=\log \conorm(C^n(x))$.
Choose $N$ and $\delta_0>0$ such that
$c_N-a_N>2N\delta_0$ everywhere, and define
\[
 r(x)=\exp\left(\frac{a_N(x)+c_N(x)}{2N}\right),
 \qquad R_n(x)=\prod_{j=0}^{n-1}r(\widetilde F^jx).
\]
The subadditivity of $a_n$ and superadditivity of $c_n$ give,
for a constant $K_N$ independent of $n$ and $x$,
\begin{align*}
 a_n(x)&\leq\frac1N\sum_{j=0}^{n-1}a_N(\widetilde F^jx)+K_N,\\
 c_n(x)&\geq\frac1N\sum_{j=0}^{n-1}c_N(\widetilde F^jx)-K_N.
\end{align*}
To obtain these inequalities, split a length-$n$ product into
blocks of length $N$ for each of the $N$ possible initial offsets,
and average. The initial and terminal products have bounded
length and contribute a uniform constant. It follows that
\[
 \|R_n^{-1}A_E^n\|\leq e^{K_N-n\delta_0},
 \qquad
 \conorm(R_n^{-1}C^n)\geq e^{-K_N+n\delta_0}.
\]
Thus the cocycle $\widehat A_x=r(x)^{-1}A_{E,x}$ is uniformly
contracting, while $\widehat C_x=r(x)^{-1}C_x$ is uniformly
expanding.

Choose an integer $L$ with
$\|\widehat A^L\|<1<\conorm(\widehat C^L)$ uniformly, and define
\[
 |v|_{E,x}^2=\sum_{j=0}^{L-1}|\widehat A_x^jv|_0^2,
 \qquad
 |w|_{Q,x}^2=\sum_{j=0}^{L-1}|\widehat C_x^jw|_0^2.
\]
All norms in these sums are the seed norms at the appropriate
forward image. In particular, the new metrics use only forward
iterates and are defined on the base. For nonzero vectors, the
telescoping identities
\begin{align*}
 |\widehat A_xv|_{E,\widetilde Fx}^2-|v|_{E,x}^2
   &=|\widehat A_x^Lv|_0^2-|v|_0^2<0,\\
 |\widehat C_xw|_{Q,\widetilde Fx}^2-|w|_{Q,x}^2
   &=|\widehat C_x^Lw|_0^2-|w|_0^2>0
\end{align*}
and compactness give a constant $0<\vartheta<1$ such that
\[
 \|A_{E,x}\|_E\leq\vartheta\,\conorm(C_x)_Q
 \qquad(x\in M).
\]

Let $H=E^{\perp_{\mathfrak g_0}}$, and identify $H$ with $Q$.
Relative to $E\oplus H$, the derivative has the form
\[
 D_x\widetilde F=\begin{pmatrix}A_{E,x}&B_x\\0&C_x\end{pmatrix}.
\]
Multiply the norm on $E$ by a sufficiently small positive constant.
This leaves the norms of the diagonal blocks unchanged, and makes
$\|B_x\|/\conorm(C_x)<\eta$ uniformly, where $0<\eta<1-\vartheta$.
For the orthogonal sum of these auxiliary metrics, set
\[
 \mathcal C^+(x)=\{|v_E|\leq|v_H|\},\qquad
 \mathcal C^-(x)=\{|v_H|\leq|v_E|\}.
\]
On the first cone, the ratio of slow to fast components after
applying $D_x\widetilde F$ is at most $\vartheta+\eta<1$. On the second
cone at $\widetilde Fx$, the ratio of fast to slow components after applying
$(D_x\widetilde F)^{-1}$ is at most $\vartheta/(1-\eta)<1$.
These are uniform strict cone inclusions.

At $p$, we have $H(p)=G_p$ and $B_p=0$. The finite forward sums
and the final rescaling are scalar on each original spectral
block. Consequently, $A$ is normal also in the auxiliary metric.
Decreasing the slow moduli and increasing the fast ones can only
improve the two cone inequalities at $p$. This proves the lemma.
\end{proof}

\begin{proof}[Proof of Theorem~\ref{thm:main:VE-mix-domination}: the construction]
Let $F$ be the $C^\infty$ expanding reference map with a dominated splitting of index $k$, and choose a fixed point $p$ by Lemma~\ref{lem:periodic-points}. Apply Lemma~\ref{lem:dominated-preparation}. The resulting map $\widetilde F$ is expanding in a smooth metric, and there are continuous one-step cone fields over the base which determine a dominated splitting of index $k$. At $p$ we write
\[
 A=D_p\widetilde F=\operatorname{diag}(A_1,A_2),\qquad \dim A_1=k,
 \quad \dim A_2=d-k.
\]
The matrix $A$ is normal in both metrics at $p$, with the same orthogonal real spectral blocks.

\medskip
\noindent\textbf{Step 1. The designed path.}
Write $A_1=Q_1S_1$ in polar form. Fix $t\in(0,1)$, sufficiently close to one as specified below, and put
\[
 S_u=\exp\big((1-u)\log S_1+u\log(t)I_k\big),
 \qquad
 c_u=\left(\frac{\det S_1}{\det S_u}\right)^{1/(d-k)},
 \qquad 0\le u\le1.
\]
Define
\[
 P_u=\operatorname{diag}(Q_1S_u,c_uA_2).
\]
Since $A_1$ is normal in the two metrics, each slow spectral modulus decreases monotonically from its original value, which exceeds one, to $t$. Moreover $c_u\ge1$. Consequently,
\[
 P_0=A,\qquad \det P_u=\det A,\qquad \conorm(P_u)\ge t
\]
in the smooth expansion metric. In the auxiliary cone metric the norm of the slow block does not increase, while the conorm of the fast block does not decrease. Therefore every $P_u$ satisfies the same strict cone inclusions at $p$.

At $u=1$, the slow block is $tQ_1$, all of whose eigenvalues have modulus $t<1$, and the fast block is uniformly expanding. Hence $P_1$ is a hyperbolic saddle matrix of stable index $k$.

\medskip
\noindent\textbf{Step 2. Local surgery and virtual expansion.}
Choose $1<a<\inf \conorm(D\widetilde F)$ and select $\ell,\varepsilon$ for the two orders as in Section~\ref{sec:common-surgery}. Fix $t\in(\ell,1)$ in the preceding path. Lemma~\ref{lem:local-precomposition} gives a diffeomorphism $h$, supported in an arbitrarily small neighbourhood of $p$, with $h(p)=p$ and
\[
 D_p(\widetilde F\circ h)=P_1,\qquad J_x(h,\omega)>1-\varepsilon\quad(x\in M).
\]
Take the derivative error small enough that $\conorm(Df)>\ell$ on the saddle support, where $f=\widetilde F\circ h$. Outside that support the conorm exceeds $a$. Use the invariant density $\omega$ of $\widetilde F$ and its bound $\tau$ in~\eqref{eq:normalized-weights}. For $f(x)=y$, put $z=h(x)$. These points $z$ run over $\widetilde F^{-1}(y)$, and
\[
 \frac{1}{J_x(f,\omega)}=
 \frac{1}{J_z(\widetilde F,\omega)J_x(h,\omega)}
 \le \frac{1}{(1-\varepsilon)J_z(\widetilde F,\omega)} .
\]
Since $h(W)=W$ and $\widetilde F|_W$ is injective, at most one preimage belongs to $W$. Write $q(y)$ for its reference weight $1/J_z(\widetilde F,\omega)$, or zero if there is no such preimage. By~\eqref{eq:normalized-weights}, $q(y)\le\tau$ and the remaining weights sum to $1-q(y)$. Thus
\begin{equation}\label{eq:branch-estimate}
\begin{aligned}
 c_\omega^{2\mu}(y;f)
 &\le \frac{q(y)\ell^{-2\mu}+(1-q(y))a^{-2\mu}}{1-\varepsilon}
 \le \Theta_\mu<1 .
\end{aligned}
\end{equation}
The last bound uses $\ell^{-2\mu}>a^{-2\mu}$. Thus $\mathbf c_\omega^{2\mu}(f)\le\Theta_\mu$, which gives $\mu$-virtual expansion by Corollary~\ref{cor:C_mu-and-VE}. The same calculation applies at $\mu_*$. On a finite cover by relatively compact inverse-branch charts, the branches and their Jacobians and conorms vary continuously with the map in $C^1$. Consequently, throughout a $C^1$ neighbourhood we have
\begin{equation}\label{eq:nearby-branches}
 \max\{\mathbf c_\omega^{2\mu}(g),\mathbf c_\omega^{2\mu_*}(g)\}<\overline{\Theta} .
\end{equation}
Finally, $J_x(f,\omega)\ge(1-\varepsilon)/\tau>1$, since~\eqref{eq:common-theta} gives $1-\varepsilon>\tau\ell^{-2\mu}>\tau$. This strict Jacobian bound also persists.

\medskip
\noindent\textbf{Step 3. Preservation of domination.}
The frozen path preserves both cones at $p$ with a uniform strict margin. The cone fields and their auxiliary metrics are continuous, and the support and its image shrink to $p$. Thus sufficiently small support and derivative error preserve the corresponding forward and inverse cone inclusions for $Df$ at every point of the support. Outside the support $f=\widetilde F$, so the inclusions already hold. The cone criterion over the inverse limit \cite[Proposition~2.13]{LIZANA_POTRIE_PUJALS_RANTER_2024} gives a dominated splitting of index $k$ for $f$. The strict inclusions persist under small $C^1$ perturbations.

The point $p$ is fixed, with derivative $P_1$, so it is a saddle of stable index $k$. Its hyperbolic continuation persists in the same neighbourhood. By Lemma~\ref{lem:periodic-points}, we may keep the saddle support disjoint from a periodic orbit of $\widetilde F$ distinct from $p$. This orbit remains repelling. The two periodic indices exclude uniform hyperbolicity on $M$. Since $h$ is isotopic to the identity, $f$ is isotopic to the original map $f_0$ through local diffeomorphisms. Finally, choose the support sufficiently small as prescribed in Section~\ref{sec:top-mix}; that subsection proves robust exactness and completes the proof.
\end{proof}

\subsection{Endomorphisms without a dominated splitting}\label{sec:endo-VE-NOdomination}

We now give the construction which excludes domination at every index.

\begin{proof}[Proof of Theorem~\ref{thm:main:VE-mix-NOdomination}: the construction]
We follow the general strategy of the previous construction, introducing further local perturbations to destroy any potential dominated splitting. Let $F$ be the $C^\infty$ expanding reference map. By Lemma~\ref{lem:periodic-points}, choose a fixed point $p$ and a periodic orbit $q_i=F^i(q_0)$, $0\le i<k_2$, disjoint from $p$, whose least-period return has positive determinant. 

Fix an adapted smooth metric. Choose orthonormal frames at the points $q_i$ so that all the matrices
\[
 A_i=D_{q_i}F:T_{q_i}M\longrightarrow T_{q_{i+1}}M
\]
have positive determinant, where indices are read modulo $k_2$. This is possible because the determinant of the full return is positive. At the fixed point use the same orthonormal basis in the source and target. Write $A_*=D_pF$ and note that $J_p F=|\det A_*|>1$.

\medskip
\noindent\textbf{Step 1. The designed matrices.}
Fix $\theta\in(0,\pi/2)$, and let $R_\theta$ be the rotation of $\mathbb R^2$ by angle $\theta$. If $d=2m$, set
\[
 L_\lambda=\operatorname{diag}
   (\lambda^{m+1},\lambda^mR_\theta,\ldots,\lambda^2R_\theta,\lambda),
 \qquad
 E_\kappa=\operatorname{diag}
   (\kappa^mR_\theta,\ldots,\kappa R_\theta).
\]
The rotation blocks of $L_\lambda$ are omitted when $d=2$. If $d=2m+1$, set
\[
 L_\lambda=\operatorname{diag}
   (\lambda^{m+1}R_\theta,\ldots,\lambda^2R_\theta,\lambda),
 \qquad
 E_\kappa=\operatorname{diag}
   (\kappa^{m+1},\kappa^mR_\theta,\ldots,\kappa R_\theta).
\]
Thus $\det L_\lambda=\lambda^D$, where
\[
 D=\begin{cases}
 d^2/4+d,&d\text{ even},\\
 (d^2+4d-1)/4,&d\text{ odd}.
 \end{cases}
\]
In particular $D\ge3$.

\medskip
\noindent\textbf{Step 2. The repelling periodic orbit.}
For $\kappa>1$, put
\[
 Q=(\det E_\kappa)^{-1/d}E_\kappa,
 \qquad \rho_i=(\det A_i)^{1/d},
 \qquad B_i=\rho_i Q^{1/k_2}.
\]
Here the block root has rotation angle $\theta/k_2$ and the positive $k_2$th roots of the scalar factors. Consequently,
\[
 \det B_i=\det A_i,
 \qquad
 B_{k_2-1}\cdots B_0=
 \frac{\prod_{i=0}^{k_2-1}\rho_i}{(\det E_\kappa)^{1/d}}E_\kappa.
\]
As $\kappa\downarrow1$, the conorm of $Q^{1/k_2}$ tends to one. Since every $\rho_i>1$, choose $\kappa$ sufficiently close to one that every $B_i$ is expanding. Lemma~\ref{lem:linear-surgery} joins each $A_i$ to $B_i$ through matrices with conorm greater than a common constant $a_1>1$. In this way we prescribe the entire periodic return while retaining expansion at every point of the orbit.

\medskip
\noindent\textbf{Step 3. The saddle fixed point.}
Choose $1<a<\min\{a_1,\inf \conorm(DF)\}$. With the simultaneous choice of orders in Section~\ref{sec:common-surgery}, choose $\ell<1$ close to one and $\varepsilon>0$ so that both inequalities in~\eqref{eq:common-theta} hold. Fix $t\in(\ell,1)$ and define
\[
 \lambda=(J_p F/t)^{1/(D-1)},\qquad
 \eta=\lambda/t,\qquad
 H_\eta=\operatorname{diag}(1,\ldots,1,\eta^{-1}).
\]
Let $I'=I$ if $\det A_*>0$, and let $I'=\operatorname{diag}(1,\ldots,1,-1)$ otherwise. We prescribe
\[
 B_*=H_\eta I'L_\lambda.
\]
The reflection acts only on the last scalar coordinate. The eigenvalue on this coordinate is $t$ or $-t$, whereas all other eigenvalues have modulus greater than one. Moreover,
\[
 \det B_*=\det A_*,\qquad \conorm(B_*)=t.
\]
Lemma~\ref{lem:linear-surgery} therefore gives a path from $A_*$ to $B_*$ with conorm at least $t$.

\medskip
\noindent\textbf{Step 4. Local surgery and gluing.}
Apply the common surgery at $p$ and at every point $q_i$, using pairwise disjoint source supports. The resulting precomposition $h$ fixes all these points, so $f=F\circ h$ retains the selected fixed point and the periodic itinerary. Its derivatives at these points are $B_*$ and $B_i$, respectively. In particular, $p$ is a saddle of stable index one, and the second orbit is repelling. The map $h$ is isotopic to the identity, so $f$ is isotopic to $F$, and hence to $f_0$, through local diffeomorphisms.

Choose the derivative errors so that $J_x(h,\omega)>1-\varepsilon$ everywhere, the conorm exceeds $\ell$ on the saddle support and exceeds $a$ on every support at $q_i$. Off these supports $Df=DF$ and the conorm exceeds $a$ there as well. Thus only the branch in $W$ can require the bound $\ell$. Its reference weight is at most $\tau$, while all the $q_i$ branches are included among the expanding terms. Applying~\eqref{eq:branch-estimate} with $F$ as reference gives~\eqref{eq:nearby-branches} at both orders and the same strict lower bound for $J_x(f,\omega)$. We choose the support sizes as in Section~\ref{sec:top-mix}.

\medskip
\noindent\textbf{Step 5. The obstruction to dominated splitting.}
Suppose that $f$ admits a dominated splitting of slow dimension $j$, where $1\le j\le d-1$. Restricting the splitting to the periodic prehistory of either selected orbit, and iterating the domination inequality, forces a strict gap between the $j$th and $(j+1)$st eigenvalue moduli of the corresponding return, ordered increasingly.

At $p$, the weakest eigenvalue is scalar, followed by two-dimensional nonreal conjugate blocks. In even dimension the additional strongest scalar leaves a final proper cut of slow dimension $d-1$, which is again odd. Thus every possible proper spectral cut has odd slow dimension. At $q_0$, the weakest blocks are nonreal conjugate pairs; in odd dimension the sole scalar block is the strongest one. Hence, every possible proper cut has even slow dimension. No index is compatible with both returns. This proves that $f$ admits no dominated splitting.

The selected orbits are hyperbolic, their nonreal pairs remain nonreal under sufficiently small perturbations, and the gaps between successive block moduli persist. The same parity obstruction therefore applies throughout a $C^1$ neighbourhood of $f$. Together with Section~\ref{sec:top-mix}, this completes the proof.
\end{proof}

\subsection{Robust topological exactness}\label{sec:top-mix}

To complete the proofs of Theorems~\ref{thm:main:VE-mix-domination}
and~\ref{thm:main:VE-mix-NOdomination}, it remains to show that the
constructed endomorphism $f$ is robustly topologically mixing.
We prove the stronger property of topological exactness. The general
strategy is inspired by the method of
\cite{Iglesias_Lizana_Portela_RobustTransitivity2016}.
We first obtain a covering property for balls of a fixed radius,
and then extend it to arbitrary nonempty open sets.

Let $F$ denote the $C^\infty$ uniformly expanding reference map in either
construction, and let $p$ be the fixed point where the saddle is
created. We use the smooth adapted metric chosen in the construction
and the fixed smooth density $\omega$ from the branch estimate.
Choose $1<a<\inf_M\conorm(DF)$ and $L>\sup_M\|DF\|$.
There is $R>0$ such that
\begin{equation}\label{eq:local-expansion}
 d(Fx,Fy)\ge a\,d(x,y)\qquad(d(x,y)\le R).
\end{equation}
Indeed, inverse branches of $F$ on small convex balls are $a^{-1}$-Lipschitz. A finite cover by their images and a Lebesgue number give the same $R$ on $M$. In particular, points in one fibre of $F$ are more than $R$ apart.

\begin{lemma}[Covering at a fixed scale]
\label{lem:fixed-scale-covering}
Let $F$ be a topologically exact local diffeomorphism of a closed
connected manifold. For every $r>0$, there exist an integer $N\geq1$
and a $C^0$ neighbourhood $\mathcal V_F$ of $F$ such that
\[
 g^N(B(x,r))=M
 \qquad(x\in M,\ g\in\mathcal V_F).
\]
\end{lemma}

\begin{proof}
Choose a finite open cover $V_1,\ldots,V_m$ of $M$ with
$\operatorname{diam}(V_i)<r$. Since $F$ is exact and surjective,
there is one integer $N$ such that $F^N(V_i)=M$ for every $i$.

Given $y\in M$ and $i$, choose $z\in V_i$ with $F^N(z)=y$ and a
relatively compact coordinate neighbourhood $D\Subset V_i$ such
that $F^N|_D$ is a diffeomorphism onto a coordinate ball centred
at $y$. A smaller concentric ball is separated from
$F^N(\partial D)$. Every map sufficiently uniformly close to $F^N$
has the same nonzero local degree on $D$ for targets in that smaller
ball, and therefore covers it. Compactness and the finiteness of the
cover give a common tolerance. Continuity of $g\mapsto g^N$ in the
$C^0$ topology gives $\mathcal V_F$.

Finally, for any $x\in M$, some $V_i$ contains $x$, and then
$V_i\subset B(x,r)$. The degree argument is local and does not
require $M$ to be orientable.
\end{proof}

\medskip
\noindent\textbf{Choice of the neighbourhoods.}
Fix $1<\gamma<a$ and $k\ge1$ such that $\gamma^k>12$. Choose $r$ below the convexity radius so small that $12r<R/4$ and $6L^k r<R/2$. Put $U'=B(p,r)$ and $U=B(p,3r)$. Choose $\delta>0$ such that
\begin{equation}\label{eq:geometric-parameter-choice}
 2\delta<(a-\gamma)r,\quad \delta<3(a-1)r,\quad
 6L^k r+\delta\sum_{j=0}^{k-1}L^j<R .
\end{equation}
Decrease $\delta$ so that every map $\delta$-close to $F$ satisfies Lemma~\ref{lem:fixed-scale-covering} at radius $r$. Now put the saddle support in $B(p,r/2)$ and shrink all supports so that $d_{C^0}(h,\mathrm{id})<R/4$ and $d_{C^0}(f,F)<\delta/2$.

Distinct preimages of $f=F\circ h$ are more than $R/2$ apart. This gives injectivity on sets of diameter at most $12r$ for all $C^1$-nearby maps. Indeed, otherwise pairs of distinct points at distance at most $12r$ with the same image under $g_i\to f$ would converge along a subsequence to the same point, contradicting uniform local injectivity there by the inverse function theorem. By the strict Jacobian bound following~\eqref{eq:nearby-branches} and expansion outside the saddle support, there exist $\beta,\lambda>1$ and a $C^1$ neighbourhood $\mathcal U_f$ such that every $g\in\mathcal U_f$ is a local diffeomorphism with this injectivity property and
\begin{equation}\label{eq:geometric-common-properties}
\begin{gathered}
 J_x(g,\omega)>\beta\quad(x\in M),\qquad
 \conorm(D_xg)>\lambda\quad(x\notin U'),\\
 d_{C^0}(g,F)<\delta,\qquad g^N(B(x,r))=M\quad(x\in M).
\end{gathered}
\end{equation}

\medskip
\noindent\textbf{Diameter and annulus estimates.}
If $Y$ is connected and $D=\operatorname{diam}(Y)\ge r$, then
\begin{equation}\label{eq:diameter-at-scale}
 \operatorname{diam}(gY)\ge a\min\{D,12r\}-2\delta
 >\gamma\min\{D,12r\}.
\end{equation}
Indeed, distances between pairs of points of $Y$ form an interval containing zero with supremum $D$. Use pairs with distance approaching $\min\{D,12r\}$ from below in~\eqref{eq:local-expansion}. Thus a diameter greater than $12r$ remains greater than $12r$ at all later times.

Let $A=B(p,6r)\setminus\overline{B(p,3r)}$. For $x\in A$ write $d_j=d(g^jx,p)$. Since $F(p)=p$, while $d_j<R$ we have $ad_j-\delta\le d_{j+1}\le Ld_j+\delta$. By~\eqref{eq:geometric-parameter-choice}, induction gives $3r<d_j<R$ for $0\le j\le k$. Hence
\begin{equation}\label{eq:annulus-avoidance}
 g^j(A)\cap U=\varnothing\qquad(0\le j\le k).
\end{equation}

\begin{proposition}\label{prop:keep-away-a-point}
For every $g\in\mathcal U_f$ and every nonempty open set $V\subset M$,
there exist $z\in V$ and an integer $n_0\geq0$ such that
\[
 g^n(z)\notin U
 \qquad(n\geq n_0).
\]
\end{proposition}

\begin{proof}
Take a small open ball $V_0\Subset V$. As long as $\operatorname{diam}(g^j V_0)\le12r$, the restriction of $g$ to $g^j V_0$ is injective. Change of variables then gives $\omega(g^{j+1}V_0)\ge\beta\,\omega(g^jV_0)$. Since $\omega(M)=1$, some image has diameter greater than $12r$. By~\eqref{eq:diameter-at-scale}, every subsequent image has this property.

If all those images avoid $U$, any $z\in V_0$ works. Otherwise choose $n_1$ so that $Y=g^{n_1}V_0$ has diameter greater than $12r$ and meets $U$. It also meets the complement of $\overline{B(p,6r)}$. A path in the connected open set $Y$ joining these regions has a compact subpath in $A$ from radius $7r/2$ to radius $11r/2$. A small connected open neighbourhood $W_1$ of that subpath has $\overline W_1\subset Y\cap A$ and diameter greater than $r$.

Starting with $W_i$ at time $n_i$, stop if all its forward images avoid $U$. Otherwise let $m_i$ be its first positive return time to $U$, meaning $g^{m_i}(W_i)\cap U\ne\varnothing$. By~\eqref{eq:annulus-avoidance}, $m_i>k$. Repeated use of~\eqref{eq:diameter-at-scale} gives $\operatorname{diam}(g^{m_i}W_i)>12r$: until this scale is reached the diameter grows by a factor greater than $\gamma$. The same path selection gives a connected open $W_{i+1}$ of diameter greater than $r$ with
\[
 n_{i+1}=n_i+m_i,\qquad
 \overline W_{i+1}\subset g^{m_i}(W_i)\cap A
\]
as in Figure~\ref{fig:W_i}. Since $U$ is open, $g^j(\overline W_i)$ avoids $U$ for $0\le j<m_i$.

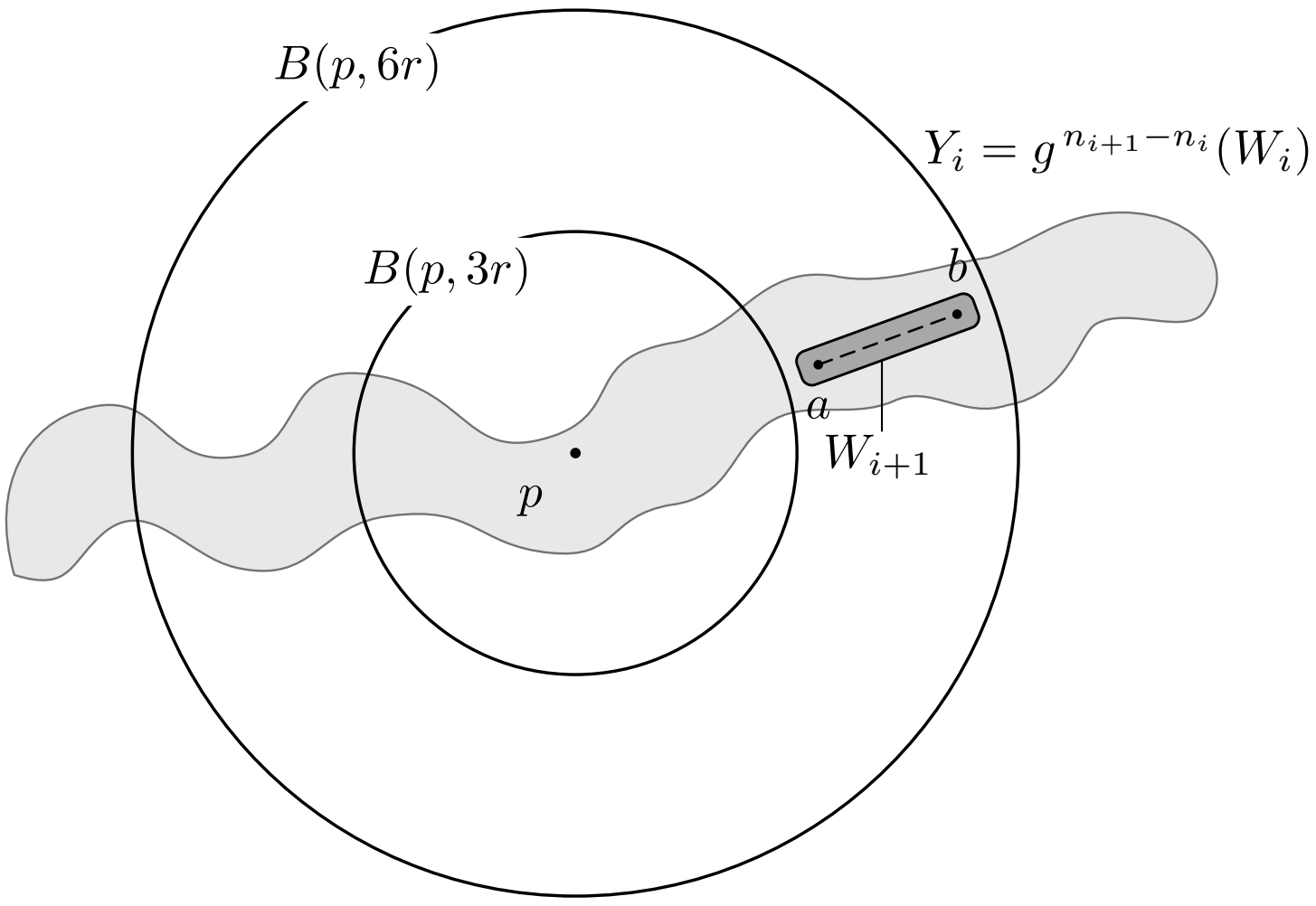
\begin{figure}[tbp]
    \centering
    \begin{tikzpicture}[
        x=0.54cm,
        y=0.54cm,
        line cap=round,
        line join=round,
        font=\small
    ]

        \path[
            fill=black!9,
            draw=black!55,
            line width=0.45pt
        ]
            (-7.60,-1.65)
            .. controls (-7.95,-0.40) and (-7.40,0.40)
                .. (-6.65,0.60)
            .. controls (-5.60,0.90) and (-5.65,-0.20)
                .. (-4.60,-0.05)
            .. controls (-3.60,0.05) and (-4.05,1.30)
                .. (-2.70,1.05)
            .. controls (-1.40,0.85) and (-1.50,-0.20)
                .. (-0.25,0.25)
            .. controls (0.65,0.60) and (0.10,1.30)
                .. (1.35,1.50)
            .. controls (2.25,1.65) and (2.45,2.55)
                .. (3.50,2.40)
            .. controls (4.20,2.25) and (4.90,2.55)
                .. (5.60,2.65)
            .. controls (6.10,2.80) and (6.50,3.20)
                .. (7.20,3.25)
            .. controls (8.30,3.35) and (9.00,2.60)
                .. (8.55,1.95)
            .. controls (8.30,1.55) and (7.50,2.00)
                .. (7.05,1.75)
            .. controls (6.80,1.60) and (6.70,0.80)
                .. (5.85,0.65)
            .. controls (5.25,0.45) and (4.80,0.95)
                .. (4.30,0.70)
            .. controls (3.70,0.45) and (3.10,0.75)
                .. (2.60,0.40)
            .. controls (2.10,0.05) and (2.10,-0.60)
                .. (1.30,-0.70)
            .. controls (0.40,-0.85) and (0.60,-1.45)
                .. (-0.35,-1.35)
            .. controls (-1.35,-1.25) and (-1.35,-0.70)
                .. (-2.50,-0.85)
            .. controls (-3.50,-0.95) and (-3.50,-1.80)
                .. (-4.60,-1.55)
            .. controls (-5.25,-1.40) and (-5.75,-0.60)
                .. (-6.35,-1.05)
            .. controls (-6.85,-1.45) and (-6.80,-1.90)
                .. (-7.60,-1.65)
            -- cycle;

        \draw[line width=0.65pt]
            (0,0) circle[radius=6];
        \draw[line width=0.65pt]
            (0,0) circle[radius=3];

        \fill (0,0) circle[radius=1.1pt];
        \node[below left=3pt] at (0,0)
            {$p$};

        \node[fill=white,inner sep=2pt] at (-2.95,5.23)
            {$B(p,6r)$};
        \node[fill=white,inner sep=2pt] at (-1.74,2.46)
            {$B(p,3r)$};

        \begin{scope}[rotate=20]
            \path[
                fill=black!34,
                draw=black,
                line width=0.55pt,
                rounded corners=2.2pt
            ]
                (3.23,-0.24) rectangle (5.77,0.24);

            \draw[densely dashed,line width=0.5pt]
                (3.5,0) -- (5.5,0);

            \fill (3.5,0) circle[radius=1.0pt];
            \fill (5.5,0) circle[radius=1.0pt];
        \end{scope}

        \node[below=3pt] at (20:3.5) {$a$};
        \node[above=3pt] at (20:5.5) {$b$};

        \node at (4.10,-0.05) {$W_{i+1}$};
        \draw[line width=0.4pt]
            (4.15,0.30) -- (4.15,1.25);

        \node[above=4pt,align=center] at (7.35,3.25)
            {$Y_i=g^{\,n_{i+1}-n_i}(W_i)$};
    \end{tikzpicture}

    \caption{Inductive selection of $W_{i+1}$.}
    \label{fig:W_i}
\end{figure}

If the construction stops, choose a point in the last $W_i$ and take successive preimages in the earlier $W_j$ and finally in $V_0$. This gives the required orbit. Otherwise consider the compact sets
\[
 K_i=\overline V_0\cap\bigcap_{j=1}^i (g^{n_j})^{-1}(\overline W_j).
\]
Each is nonempty by the same finite choice of preimages, and $K_{i+1}\subset K_i$. Take $z\in\bigcap_i K_i\subset V$. For $n_i\le n<n_{i+1}$, the point $g^nz$ belongs to $g^{n-n_i}(\overline W_i)$ and hence lies outside $U$. This proves the proposition.
\end{proof}

\begin{proof}[End of the proofs of
Theorems~\ref{thm:main:VE-mix-domination}
and~\ref{thm:main:VE-mix-NOdomination}]
Fix $g\in\mathcal U_f$ and a nonempty open set $V\subset M$.
Choose $z\in V$ and $n_0$ as in
Proposition~\ref{prop:keep-away-a-point}, and set $x=g^{n_0}(z)$.
Then
\[
 d(g^j(x),p)\geq3r
 \qquad(j\geq0).
\]
Consequently, every ball $B(g^j(x),r)$ lies in the region
where $\conorm(Dg)>\lambda$.

Let $H_j$ be the inverse branch of $g$ on $B(g^{j+1}(x),r)$
which sends $g^{j+1}(x)$ to $g^j(x)$. This branch is defined
throughout the ball because the ball is simply connected and $g$
is a covering map. For every $0<\rho\leq r$, we claim that
\[
 H_j(B(g^{j+1}(x),\rho))
 \subset B(g^j(x),\rho/\lambda).
\]
To prove the claim, lift a radial geodesic through this branch.
As long as the lift stays in $B(g^j(x),r)$, its speed is reduced
by at least the factor $\lambda^{-1}$. It cannot reach the
boundary of that ball, since its length up to any proposed first
exit would be less than $r/\lambda<r$. This proves the inclusion.

Composing these inverse branches gives
\[
 (H_0\circ\cdots\circ H_{j-1})(B(g^j(x),r))
 \subset B(x,r\lambda^{-j}).
\]
For sufficiently large $j$, the ball on the right lies in the
open set $g^{n_0}(V)$. Hence
\[
 B(g^{n_0+j}(z),r)\subset g^{n_0+j}(V).
\]
Applying the fixed-scale covering property
in~\eqref{eq:geometric-common-properties}, we obtain
$g^{n_0+j+N}(V)=M$. All later images also equal $M$, since $g$
is surjective. Thus every map in $\mathcal U_f$ is topologically
exact, and in particular topologically mixing.
\end{proof}

\section{Proof of exponential mixing}\label{sec:proof-exp-mix}
We use the following results of Tsujii \cite{Tsujii_VirtuallyExpandingDynamics_2023} to prove exponential mixing for the $C^\infty$ maps in our constructions.

\begin{theorem}[{\cite{Tsujii_VirtuallyExpandingDynamics_2023}}]\label{thm:tsujii-VE}
Let $f$ be a $C^\infty$ local diffeomorphism. If $f\in \mathcal{VE}^{\mu}(M)$ for some $\mu>0$, then the Perron--Frobenius operator $P_f$ is quasi-compact on the Sobolev space $H^\mu(M)$. Its spectral radius is one and its essential spectral radius is strictly smaller than one.
\end{theorem}

\begin{theorem}[{\cite[Corollary, p.~293]{Tsujii_VirtuallyExpandingDynamics_2023}}]\label{cor:tsujii}
Let $f$ be a $C^\infty$ local diffeomorphism in $\mathcal{VE}^\mu(M)$, $\mu>0$. Then there are finitely many absolutely continuous ergodic invariant probability measures whose densities with respect to volume are in $H^\mu(M)$, and volume-almost every point of $M$ is generic for one of them.
\end{theorem}

We now apply these results to our setting.

\begin{theorem}\label{thm:unique-density}
Let $\mu>\dim(M)/2$ and let $f\colon M\to M$ be a $C^\infty$ local diffeomorphism in the class $\mathcal{VE}^{\mu}$. If $f$ is transitive, then $f$ admits a unique absolutely continuous invariant probability measure $\nu$. This measure is ergodic and has full support. If $f$ is topologically exact, then its continuous invariant density is everywhere positive and $\nu$ is equivalent to volume.
\end{theorem}

\begin{proof}
By Theorem~\ref{cor:tsujii}, $f$ admits finitely many absolutely continuous ergodic invariant measures $\nu_1,\ldots,\nu_k$ with corresponding densities $\phi_1,\ldots,\phi_k\in H^\mu(M)$. Furthermore, there exist disjoint measurable sets $X_1,\ldots,X_k$ whose union has full volume, such that for every $x\in X_j$ and every continuous function $\psi\colon M\to\R$,
\[
  \lim_{n\to\infty}\frac1n\sum_{i=0}^{n-1}\psi(f^i(x))=\int_M\psi\,d\nu_j.
\]
The invariance of $\nu_j$ implies that, for volume-almost every $p\in M$,
\begin{equation}\label{eq:perron-fixed}
  \phi_j(p)=\sum_{f(q)=p}\frac{\phi_j(q)}{J_q f}.
\end{equation}
By Sobolev embedding, each $\phi_j$ has a continuous representative, which we continue to denote by $\phi_j$. Both sides of \eqref{eq:perron-fixed} are then continuous, so the equality holds at every point. In particular, the nonempty open set $U_j=\{\phi_j>0\}$ is forward invariant under $f$.

By transitivity, any two of the sets $U_j$ intersect. On their open intersection both densities are positive, which contradicts the mutual singularity of distinct ergodic invariant probabilities. Hence $k=1$. Transitivity also implies that $U_1$ is dense, since a forward iterate of $U_1$ meets every nonempty open set. Thus $\nu_1$ has full support.

By Theorem~\ref{cor:tsujii}, volume-almost every point is generic for $\nu_1$. If $\eta$ is any absolutely continuous invariant probability, the same holds $\eta$-almost everywhere. For each continuous $\psi$, integrate its Birkhoff averages against $\eta$. By invariance their integrals are all $\int\psi\,d\eta$, while by dominated convergence they tend to $\int\psi\,d\nu_1$. Hence $\eta=\nu_1$.

Suppose now that $f$ is topologically exact. Choose a nonempty open $V\subset U_1$ and $N$ such that $f^N(V)=M$. For each $p\in M$, take $q\in V$ with $f^N(q)=p$. Iterating \eqref{eq:perron-fixed} gives
\[
  \phi_1(p)\geq \frac{\phi_1(q)}{J_q f^N}>0.
\]
It follows that $\nu_1$ is equivalent to volume.
\end{proof}

\begin{theorem}[Exponential mixing]\label{thm:VE+exact:exp-mixing}
{If $f$ is a $C^\infty$ topologically exact local diffeomorphism in $\mathcal{VE}^{\mu}(M)$ with $\mu>d/2$, then $P_f$ has a spectral gap on $H^\mu(M)$. Its unique absolutely continuous invariant probability is exponentially mixing for H\"older observables against bounded observables. In particular, this holds for every $C^\infty$ map in the open sets of Theorems~\ref{thm:main:VE-mix-domination} and~\ref{thm:main:VE-mix-NOdomination}, using their simultaneous order $\mu_*>d/2$.}
\end{theorem}
\begin{proof}
By Theorem~\ref{thm:tsujii-VE}, the essential spectral radius of $P_f$ on $H^\mu(M)$ is smaller than one. By Theorem~\ref{thm:unique-density}, the density $\phi_1$ of its unique absolutely continuous invariant probability $\nu$ is continuous and everywhere positive.

We first show that the eigenvalue $1$ is algebraically simple. If $P_fu=u$ and $u$ is real, positivity gives $P_f|u|\geq|u|$. Since $P_f$ preserves integrals, equality holds almost everywhere. Thus the positive and negative parts of $u$ are invariant. By uniqueness in Theorem~\ref{thm:unique-density}, each is a multiple of $\phi_1$. Applying this also to real and imaginary parts shows that the fixed space is spanned by $\phi_1$. A nontrivial Jordan block at $1$ would therefore give some $v$ with $P_fv-v=\phi_1$. Integrating this identity yields $0=1$.

We claim that $P_f$ has no other eigenvalue on the unit circle. Suppose $P_f\phi=\lambda\phi$, where $|\lambda|=1$ and $\phi\neq0$. As above, $P_f|\phi|\geq|\phi|$, and preservation of the integral gives equality. Hence $|\phi|$ is an invariant density up to normalization. By uniqueness, after rescaling $\phi$ we have $|\phi|=\phi_1$ everywhere, since both functions are continuous. Write $z=\phi/\phi_1\colon M\to S^1$. The eigenfunction equation gives
\[
  \lambda z(x)=\sum_{f(y)=x}
  \frac{\phi_1(y)}{J_y f\,\phi_1(x)}\,z(y).
\]
By \eqref{eq:perron-fixed}, the coefficients are positive and sum to one. Since the left-hand side has modulus one, equality in the triangle inequality implies $z(y)=\lambda z(f(y))$ for every $y\in M$.

Given $\varepsilon>0$, take a nonempty open set $V$ with $\operatorname{diam}z(V)<\varepsilon$. By exactness, $f^N(V)=M$ for some $N$. Thus $z(M)=\lambda^{-N}z(V)$, and $\operatorname{diam}z(M)<\varepsilon$. It follows that $z$ is constant and $\lambda=1$. The quasi-compact decomposition of Section~\ref{sec:pre} now gives the spectral gap. Since $P_f$ preserves integrals and $\int_M\phi_1\,d\mathrm{vol}=1$, its spectral projection at $1$ is $u\mapsto\phi_1\int_M u\,d\mathrm{vol}$.

Finally, write $\nu(a)=\int_M a\,d\nu$. By transfer duality and the spectral gap, there exist $C>0$ and $0<\rho<1$ such that, for $a\in C^\infty(M)$ and $b\in L^\infty(\nu)$,
\[
 \left|\int_M a\,(b\circ f^n)\,d\nu-\nu(a)\nu(b)\right|
 =\left|\int_M b\bigl(P_f^n(a\phi_1)-\phi_1\nu(a)\bigr)\,d\mathrm{vol}\right|
 \leq C\rho^n\|a\phi_1\|_{H^\mu}\|b\|_\infty .
\]
For $a\in C^\alpha(M)$, $0<\alpha\leq1$, fix an integer $K>\mu$. Mollification in local charts and a partition of unity give smooth $a_\varepsilon$ with
\[
 \|a-a_\varepsilon\|_\infty\leq C\varepsilon^\alpha\|a\|_{C^\alpha},
 \qquad
 \|a_\varepsilon\|_{H^\mu}\leq C\varepsilon^{-K}\|a\|_{C^\alpha}.
\]
Since $\mu>d/2$, $H^\mu(M)$ is an algebra. Applying the preceding correlation estimate to $a_\varepsilon$ and bounding the two approximation errors gives
\[
 \left|\int_M a\,(b\circ f^n)\,d\nu-\nu(a)\nu(b)\right|
 \leq C_\alpha\bigl(\varepsilon^\alpha+\rho^n\varepsilon^{-K}\bigr)
        \|a\|_{C^\alpha}\|b\|_\infty .
\]
Taking $\varepsilon=\rho^{n/(K+\alpha)}$ proves exponential mixing for H\"older observables.
\end{proof}

{Theorem~\ref{thm:main:exp-mix-general} follows by applying Theorem~\ref{thm:VE+exact:exp-mixing} to the neighbourhood of Theorem~\ref{thm:main:VE-mix-NOdomination} at order $\mu_*$. Theorem~\ref{thm:main:dominated} follows in the same way from Theorem~\ref{thm:main:VE-mix-domination} and hyperbolic continuation of the saddle. The neighbourhoods may be taken inside the isotopy class, by the short-geodesic interpolation of $C^1$-nearby local diffeomorphisms.}

\section{Further comments and questions}
\label{sec:open-problems}

\subsection*{Virtual expansion and conservative perturbations}

How large is the class of virtually expanding maps among $C^\infty$ volume-expanding local diffeomorphisms? Tsujii suggests first considering genericity in the partially hyperbolic setting \cite[Remark~2]{Tsujii_VirtuallyExpandingDynamics_2023}. One can also ask whether every $C^\infty$ volume-expanding local diffeomorphism can be approximated in the $C^1$ topology by $C^\infty$ virtually expanding maps.

Tsujii's toral example has an invariant vertical direction with exponent zero \cite{Tsujii_VirtuallyExpandingDynamics_2023}. Can one construct a $C^1$-open family of virtually expanding local diffeomorphisms in which every $C^\infty$ member is exponentially mixing and has a zero Lyapunov exponent for its absolutely continuous invariant probability?

{Can the local precomposition $h$ in Lemma~\ref{lem:local-precomposition} be chosen to preserve the prescribed density $\omega$ exactly, with the same derivative estimates and strict cone inclusions? Teixeira's conservative linearization theorem gives a starting point \cite{Teixeira_ConservativePasting_2020}. On a symplectic manifold one can ask for a symplectic $h$ when the precomposition path $A^{-1}P_t$ is symplectic in Darboux coordinates.}

\subsection*{Exponential mixing vs. the Bernoulli property}

Does exponential mixing imply the Bernoulli property? For diffeomorphisms preserving a smooth probability, Dolgopyat, Kanigowski and Rodr\'iguez Hertz proved the following result.

\begin{theorem*}[{\cite{DKRH}}]
Let $f \colon (M,\mu) \to (M,\mu)$ be a $C^{1+\alpha}$ diffeomorphism of a compact
manifold preserving a smooth probability measure $\mu$.
If $(f,\mu)$ is exponentially mixing for H\"older observables, then
$(f,\mu)$ is Bernoulli.
\end{theorem*}
Maldonado obtains the same conclusion for exponentially mixing SRB measures of diffeomorphisms \cite{Maldonado_SRB_Bernoulli_2025}. In the non-invertible setting, Andersson, Carrasco and Saghin establish the Bernoulli property for certain robust families of area-preserving toral endomorphisms \cite{andersson-composito2025}.

{In the non-invertible setting, let $f:M\to M$ be a $C^{1+\alpha}$ endomorphism preserving a smooth probability measure $\nu$. If $(f,\nu)$ is exponentially mixing for H\"older observables, must its natural extension $(\widehat f,\widehat\nu)$ be Bernoulli?}

\subsection*{Cocycles and virtual hyperbolicity}

Can virtual expansion be formulated for a linear cocycle over a non-invertible base? Such a criterion should specify how the action on a fiber covector is averaged over inverse branches. One could then apply it to the derivative of a nonlinear fiber map, or to the complementary bundle of a uniformly contracting invariant bundle. In the latter case, does the resulting condition of \emph{virtual hyperbolicity} give a spectral gap on an anisotropic space and exponential decay of correlations? The spaces used for hyperbolic diffeomorphisms in \cite{Baladi_Tsujii_AnisotropicSpaces_2007} provide a reference for the contracting directions.

The following two examples use the same formula on $\mathbb T^3$. For a hyperbolic $2\times2$ integer matrix $A$ of saddle type and $n\geq1$, set
\[
 F_{A,n}(x,y,z)=
 \bigl(A^n(x,y),\ z+\|A^n\|\sin(2\pi x)\bigr)\pmod{\mathbb Z^3}.
\]
The vertical derivative is the identity for every $n$. When $\det A>1$, distinct prehistories of the base point can nevertheless produce different actions on covectors. Does this give a virtual expansion estimate transverse to the contracting direction for large $n$? Castorrini and Fernando obtain exponential mixing for circle extensions of a class of partially hyperbolic toral endomorphisms under a quantitative transversality condition \cite{Castorrini_Fernando_2026}. A concrete question is which estimate can be verified for the saddle base $A^n$ and the sine coupling above.

When $A\in\mathrm{SL}(2,\mathbb Z)$, the same formula defines a diffeomorphism. Can an average over local stable leaves play the role of the average over inverse branches? In this case the example is a circle extension of an Anosov automorphism, and any proposed criterion can be compared with the spectral estimates of Naud \cite{Naud_CircleExtensions_2019}.

\appendix
\section{Non-uniform expansion and positive Lyapunov exponents}\label{sec:nonuniform-expansion}

The branch estimate in Section~\ref{sec:construction-VE} also controls the volume of points with small average expansion.

\begin{proposition}\label{prop:non-uniform-expansion}
Use the smooth adapted metric chosen for each construction. After decreasing the neighbourhoods in Theorems~\ref{thm:main:VE-mix-domination} and~\ref{thm:main:VE-mix-NOdomination}, there is a constant $c>0$ such that, for every map $g$ in either neighbourhood and Lebesgue almost every $x\in M$,
\begin{equation}\label{eq:non-uniform-expansion}
 \limsup_{n\to\infty}\frac1n\sum_{j=0}^{n-1}
 \log\bigl\|(D_{g^j(x)}g)^{-1}\bigr\|\le -c.
\end{equation}
In particular,
\begin{equation}\label{eq:positive-conorm-growth}
 \liminf_{n\to\infty}\frac1n\log \conorm(D_xg^n)\ge c.
\end{equation}
Every absolutely continuous $g$-invariant probability measure has only positive Lyapunov exponents.
\end{proposition}

\begin{proof}
Fix one of the constructed maps $f$ and its reference density $\omega$. Write $U_0=B(p,r_0)$ and $W=B(p,r_1)$ as in Section~\ref{sec:common-surgery}. With $u=d(p,x)$ define
\begin{equation}\label{eq:fixed-lower-bound}
 b(x)=\begin{cases}
 \log\ell, & u\le r_0,\\
 \log\ell+\dfrac{u-r_0}{r_1-r_0}(\log a-\log\ell), & r_0<u<r_1,\\
 \log a, & u\ge r_1 .
 \end{cases}
\end{equation}
This function is continuous. On $\overline U_0$ the conorm of $Df$ exceeds $\ell$, and off $U_0$ it exceeds $a$. Hence $\log\conorm(D_xf)>b(x)$ everywhere. In the fibre computation~\eqref{eq:branch-estimate}, replacing the conorm factor by $e^{-2\mu b(x)}$ gives the same bound $\Theta_\mu$, since this factor is at most $\ell^{-2\mu}$ on $W$ and equals $a^{-2\mu}$ elsewhere. By compactness and continuity of the inverse branches, both estimates persist on a $C^1$ neighbourhood $\mathcal U$ in the form
\[
 \log\conorm(D_xg)\ge b(x),\qquad
 \sup_{y\in M}\sum_{g(x)=y}\frac{e^{-2\mu b(x)}}{J_x(g,\omega)}\le\overline{\Theta}<1 .
\]
For $g\in\mathcal U$, put $S_nb(x)=\sum_{j=0}^{n-1} b(g^jx)$. Grouping preimages of $g^{n+1}$ according to $z=g^nx$, the Jacobian chain rule bounds the inner $n$-step sum by $\overline{\Theta}^n$ and the remaining one-step sum by $\overline{\Theta}$. Thus induction and change of variables give
\begin{equation}\label{eq:expansion-exponential-moment}
 \int_M e^{-2\mu S_nb(x)}\,d\omega(x)
 =\int_M\sum_{g^n(x)=y}\frac{e^{-2\mu S_nb(x)}}{J_x(g^n,\omega)}\,d\omega(y)
 \le\overline{\Theta}^n .
\end{equation}
Notice that we do not assume that $\omega$ is invariant under $g$.

Choose $c>0$ such that $\rho:=e^{2\mu c}\overline{\Theta}<1$, and define
\[
 E_n(g):=\{x\in M:S_nb(x)\le cn\}.
\]
By~\eqref{eq:expansion-exponential-moment},
\[
 \omega(E_n(g))
 \le e^{2\mu cn}\int_M\exp(-2\mu S_nb(x))\,d\omega(x)
 \le\rho^n.
\]
Thus $\sum_{n\ge1}\omega(E_n(g))<\infty$. The Borel--Cantelli lemma implies that, for $\omega$ almost every $x$, there exists $n_0(x)$ such that
\[
 \sum_{j=0}^{n-1}b(g^j(x))>cn
 \qquad\text{for every }n\ge n_0(x).
\]
Since $\omega$ is a smooth positive density, the same conclusion holds at Lebesgue almost every point. Using
\[
 \log\bigl\|(D_xg)^{-1}\bigr\|=-\log \conorm(D_xg)\le-b(x),
\]
we obtain~\eqref{eq:non-uniform-expansion}. Moreover, supermultiplicativity of the conorm gives
\[
 \log \conorm(D_xg^n)
 \ge\sum_{j=0}^{n-1}\log \conorm(D_{g^j(x)}g)
 \ge S_nb(x),
\]
which proves~\eqref{eq:positive-conorm-growth}. The function $b$ and the constants $\mu$ and $\overline{\Theta}$ are common to $\mathcal U$, so the same $c$ works for every $g\in\mathcal U$. Applying the argument to both constructions and taking the smaller of the two constants proves the stated uniform assertion.

Finally, let $\nu$ be an absolutely continuous $g$-invariant probability measure. Formula~\eqref{eq:positive-conorm-growth} holds at $\nu$ almost every point. Since $g$ is a $C^1$ local diffeomorphism of a compact manifold, the functions $\log^+\|Dg\|$ and $\log^+\|(Dg)^{-1}\|$ are bounded. Oseledets' theorem therefore applies, and~\eqref{eq:positive-conorm-growth} implies that every Lyapunov exponent is at least $c$.
\end{proof}

\begin{corollary}\label{cor:non-uniform-hyperbolicity}
Every $C^\infty$ map $g$ in the neighbourhoods above admits an invariant probability measure equivalent to volume, and all its Lyapunov exponents are positive at Lebesgue almost every point.
\end{corollary}

\begin{proof}
  By the simultaneous choice of orders in Section~\ref{sec:common-surgery}, each $C^\infty$ map $g$ in these neighbourhoods belongs to $\mathcal{VE}^{\mu_*}$ for $\mu_*>d/2$. The uniqueness and positivity result in Section~\ref{sec:proof-exp-mix} (Theorem~\ref{thm:unique-density}) applies since $g$ is exact. Thus its invariant probability is equivalent to volume. Proposition~\ref{prop:non-uniform-expansion} gives the assertion about Lyapunov exponents.
\end{proof}

\begin{remark}
The asymptotic conorm-growth estimate and the Lyapunov conclusion are independent of the choice of metric. The saddle fixed point belongs to the exceptional set, which is consistent with the preceding conclusions. The non-uniform expansion estimate holds throughout the $C^1$ neighbourhoods; the $C^\infty$ hypothesis is needed in the corollary to obtain an invariant probability equivalent to volume from the Sobolev theorem. These conclusions use the stronger weighted conorm estimate supplied by our constructions, and are not asserted for arbitrary virtually expanding maps.
\end{remark}

\section{Virtual expansion and the essential spectral radius}
\label{sec:essential-radius-VE}

The quantity $B_*^{2\mu}(f)$ introduced in Section~\ref{sec:VE}
has an exact interpretation in terms of the Perron--Frobenius
operator. We prove that its square root is the essential spectral
radius of $P_f$ on $H^\mu(M)$. Thus virtual expansion is equivalent
to quasi-compactness on this Sobolev space. The simplicity of the
eigenvalue $1$ and the exclusion of other peripheral eigenvalues
remain separate questions, addressed by topological exactness in
Section~\ref{sec:proof-exp-mix}.

Throughout this appendix, finite-time essential norms on $H^\mu(M)$
are computed using~\eqref{eq:sobolev-laplacian-norm}, for the same
metric and induced volume that define $B^{2\mu}$. We use the
operator notation of Section~\ref{subsec:linear-operators}.

\begin{theorem}\label{thm:appB-essential-radius}
Let $f:M\to M$ be a $C^\infty$ local diffeomorphism and let $\mu>0$.
Then, for every $n\geq1$,
\begin{equation}\label{eq:appB-essential-norm}
 \|P_f^n\|_{\mathrm{ess}}^2=B^{2\mu}(f^n).
\end{equation}
Consequently,
\begin{equation}\label{eq:appB-essential-radius}
 \rho_{\mathrm{ess}}\bigl(P_f:H^\mu(M)\to H^\mu(M)\bigr)
 =\bigl(B_*^{2\mu}(f)\bigr)^{1/2}.
\end{equation}
In particular, the following conditions are equivalent:
\begin{enumerate}
 \item $f\in\mathcal{VE}^\mu(M)$;
 \item $\rho_{\mathrm{ess}}(P_f|_{H^\mu})<1$;
 \item $P_f$ is quasi-compact on $H^\mu(M)$.
\end{enumerate}
When these conditions hold, $\rho(P_f|_{H^\mu})=1$.
\end{theorem}

\begin{proof}
Fix $n\geq1$, and write $F=f^n$ and $L=P_F=P_f^n$. Recall that $\Lambda=(I+\Delta)^{1/2}$, where $\Delta\geq0$
is the Laplace--Beltrami operator, and that the equivalent
Sobolev norm is given by
\[
 \|u\|_{H^\mu,\Delta}
 =\|\Lambda^\mu u\|_{L^2(\mathrm{vol})}.
\]
Thus $\Lambda^\mu:H^\mu(M)\to L^2(\mathrm{vol})$
is an isometric isomorphism, with inverse $\Lambda^{-\mu}$.
Conjugating $L$ by this isomorphism, define
\[
 T=\Lambda^\mu L\Lambda^{-\mu}.
\]
Since conjugation by an isometric isomorphism preserves
operator norms and compact operators, we have
$\|T\|_{\mathrm{ess}}=\|L\|_{\mathrm{ess}}$.
By~\eqref{eq:PF-L2-adjoint}, $L^*w=w\circ F$ on
$L^2(\mathrm{vol})$. Since $\Lambda^\mu$ is self-adjoint,
\(
 T^*=\Lambda^{-\mu}L^*\Lambda^\mu\). 
Hence, initially on smooth functions,
\begin{equation}\label{eq:appB-TTstar}
 TT^*=\Lambda^\mu L\Lambda^{-2\mu}L^*\Lambda^\mu.
\end{equation}

We compute the leading symbol of this operator. We use the standard
calculus of classical pseudodifferential operators
\cite{Taylor_PseudoDifferentialOperators_1981}.
The principal symbol describes the leading action on localized
oscillations of high frequency. Operators of negative order are
compact on $L^2(M)$, so lower-order terms do not affect the
essential norm of an operator of order zero.
The operator $\Lambda^{-2\mu}$ has order $-2\mu$ and principal
symbol $\|\zeta\|^{-2\mu}$. Its kernel is smooth away from the
diagonal.

Choose a relatively compact evenly covered neighbourhood $V$, with
inverse branches $h_1,\ldots,h_D$ of $F$, where $D=|\deg(F)|$.
Shrinking $V$ if necessary, the sets $h_i(\overline V)$ are pairwise
disjoint. If $K_{-2\mu}(q,z)$ is the kernel of $\Lambda^{-2\mu}$
with respect to volume, then the kernel of
$L\Lambda^{-2\mu}L^*$ over $V\times V$ is
\[
 \sum_{i,j=1}^D
 \frac{K_{-2\mu}(h_i(p),h_j(y))}
 {J_{h_i(p)}F\,J_{h_j(y)}F}.
\]
For $i\ne j$, the two arguments stay away from the diagonal, so
these terms have smooth kernels. For $i=j$, the coordinate-change
formula gives a pseudodifferential operator of order $-2\mu$.
At $q=h_i(p)$, an output covector $\eta$ corresponds to the input
covector
\[
 \zeta=(D_qF)^*\eta.
\]
The change of cotangent variable cancels one of the two Jacobian
factors in the kernel. The principal symbol of
$L\Lambda^{-2\mu}L^*$ is therefore
\[
 \sum_{F(q)=p}
 \frac{\|(D_qF)^*\eta\|^{-2\mu}}{J_qF}.
\]
The kernel is smooth away from the output diagonal as well, since
$F(q)\ne F(z)$ implies $q\ne z$. These local calculations thus
describe a global classical pseudodifferential operator.
Multiplication on both sides by $\Lambda^\mu$ in
\eqref{eq:appB-TTstar} gives an operator of order zero whose
principal symbol is
\begin{equation}\label{eq:appB-principal-symbol}
 \begin{aligned}
 \sigma_0(TT^*)(p,\eta)
 =\sum_{F(q)=p}\frac{1}{J_qF}
   \left(\frac{\|\eta\|}{\|(D_qF)^*\eta\|}\right)^{2\mu}=b^{2\mu}((p,\eta);F).
 \end{aligned}
\end{equation}

For a classical pseudodifferential operator $A$ of order zero on a
closed manifold, its essential norm on $L^2$ is the supremum of
the modulus of its principal symbol on the unit cotangent bundle:
\begin{equation}\label{eq:appB-symbol-norm}
 \|A\|_{\mathrm{ess}}
 =\sup_{\substack{p\in M,\|\eta\|=1}}
   |\sigma_0(A)(p,\eta)|;
\end{equation}
see~\cite[Theorem~2]{Melo_EssentialNorm_2003}.
Applying~\eqref{eq:essential-Hilbert-identity} together with
\eqref{eq:appB-principal-symbol} and~\eqref{eq:appB-symbol-norm},
we obtain
\[
 \|P_f^n\|_{\mathrm{ess}}^2
 =\|T\|_{\mathrm{ess}}^2
 =\|TT^*\|_{\mathrm{ess}}
 =B^{2\mu}(f^n).
\]
This proves~\eqref{eq:appB-essential-norm}.
The essential spectral-radius formula~\eqref{eq:essential-radius-formula}
now gives
\[
 \begin{aligned}
 \rho_{\mathrm{ess}}(P_f|_{H^\mu})=\lim_{n\to\infty}\|P_f^n\|_{\mathrm{ess}}^{1/n}=\lim_{n\to\infty}\bigl(B^{2\mu}(f^n)\bigr)^{1/(2n)}
 =\bigl(B_*^{2\mu}(f)\bigr)^{1/2}.
 \end{aligned}
\]
The equivalence of the first two conditions follows immediately.
Since equivalent Sobolev norms have the same essential spectral
radius,~\eqref{eq:appB-essential-radius} also holds for the norm
defined using charts.

To relate them to quasi-compactness, recall that
$H^\mu(M)\hookrightarrow L^1(\mathrm{vol})$ and that $P_f$ is a
contraction on $L^1$. Thus every eigenvalue of $P_f$ on $H^\mu$
has modulus at most one. Moreover, preservation of the integral
implies $1\in\sigma(P_f|_{H^\mu})$: the nonzero bounded functional
$u\mapsto\int_Mu\,d\mathrm{vol}$ annihilates the range of $P_f-I$.
If the essential spectral radius is smaller than one, any spectral
value of modulus greater than one would be an eigenvalue, which is
impossible. Hence the spectral radius is one and the operator is
quasi-compact. Conversely, quasi-compactness implies that a spectral
value of maximal modulus is an eigenvalue. Its modulus must then
equal one, so the essential spectral radius is smaller than one.
\end{proof}

\begin{corollary}\label{cor:appB-open-essential-bound}
Let $f$ be a $C^\infty$ local diffeomorphism and let $\mu>0$. If
$B^{2\mu}(f^N)<1$ for some $N\geq1$, then there are a $C^1$
neighbourhood $\mathcal U$ of $f$ and a constant $0<\vartheta<1$
such that every $C^\infty$ map $g\in\mathcal U$ satisfies
\[
 \rho_{\mathrm{ess}}(P_g|_{H^\mu})
 \leq\|P_g^N\|_{\mathrm{ess}}^{1/N}
 <\vartheta.
\]
\end{corollary}

\begin{proof}
For a fixed $N\geq1$, the inverse branches of $g^N$, together
with their derivatives and Jacobians, depend continuously on $g$
in the $C^1$ topology. Since the unit cotangent bundle is compact,
it follows that the map
\(
 g\longmapsto B^{2\mu}(g^N)
\)
is $C^1$-continuous. Now, choose $0<\vartheta<1$ such that
\(
 B^{2\mu}(f^N)<\vartheta^{2N}
\).
By continuity, there exists a sufficiently small $C^1$
neighbourhood $\mathcal U$ of $f$ such that
$B^{2\mu}(g^N)<\vartheta^{2N}$ for every
$g\in\mathcal U$. Hence, for every $C^\infty$ map
$g\in\mathcal U$, the essential spectral-radius formula
\eqref{eq:essential-radius-formula} and
\eqref{eq:appB-essential-norm} give
\[
 \rho_{\mathrm{ess}}(P_g|_{H^\mu})
 \leq \|P_g^N\|_{\mathrm{ess}}^{1/N}
 =\bigl(B^{2\mu}(g^N)\bigr)^{1/(2N)}
 <\vartheta.
\]
This completes the proof.
\end{proof}

\begin{remark}[Relation with exponential mixing] Note that 
Theorem~\ref{thm:appB-essential-radius} does not require transitivity,
exactness or a dominated splitting. When $f\in\mathcal{VE}^\mu(M)$ for 
$\mu>d/2$, and $f$ is topologically exact,
Theorem~\ref{thm:VE+exact:exp-mixing} supplies
the additional conclusion that $1$ is an algebraically simple
eigenvalue and that no other eigenvalue lies on the unit circle.
This gives the spectral gap used to prove exponential mixing.
The correlation-decay rate is not determined by the essential
spectral radius alone, since isolated eigenvalues may lie between
the essential spectral radius and one. Likewise, the common
essential-radius bound above does not by itself give uniform
correlation constants on the whole $C^1$ neighbourhood.
\end{remark}

\section*{Declaration on the Use of Artificial Intelligence}

The main ideas of this paper were developed in 2023-2025 and are contained in the doctoral thesis of M. Hedyehloo.
AI was only used to slightly polish the earlier version (2025) of the manuscript. In contrast, the additional results
and proofs presented in Appendices A and B were developed with the assistance of (ChatGPT-6 Astra). The authors take full responsibility
for the mathematical correctness and content of the entire
manuscript.


\begin{thebibliography}{Boc+26}

\bibitem[ABV00]{AlvesBonattiViana2000}
J. F.~Alves, C.~Bonatti, and M.~Viana,
\emph{{SRB} measures for partially hyperbolic systems whose central direction is mostly expanding},
Inventiones Mathematicae \textbf{140} (2000),
351--398,
\url{https://doi.org/10.1007/s002220000057}.

\bibitem[AL15]{AlvesLi2015}
J. F.~Alves and X.~Li,
\emph{{Gibbs--Markov--Young} structures with (stretched) exponential tail for partially hyperbolic attractors},
Advances in Mathematics \textbf{279} (2015),
405--437,
\url{https://doi.org/10.1016/j.aim.2015.02.017}.

\bibitem[ALP05]{AlvesLuzzattoPinheiro2005}
J. F.~Alves, S.~Luzzatto, and V.~Pinheiro,
\emph{Markov structures and decay of correlations for non-uniformly expanding dynamical systems},
Annales de l'Institut Henri Poincaré C, Analyse non linéaire \textbf{22} (2005),
no.~6,
817--839,
\url{https://doi.org/10.1016/j.anihpc.2004.12.002}.

\bibitem[ACS25]{andersson-composito2025}
M.~Andersson, P. D.~Carrasco, and R.~Saghin,
\emph{Non-uniformly hyperbolic endomorphisms},
Compositio Mathematica \textbf{161} (2025),
1313--1356,
\url{https://doi.org/10.1112/S0010437X2500702X}.

\bibitem[Bal00]{Baladi_PositiveTransferOperators_2000}
V.~Baladi,
\emph{Positive Transfer Operators and Decay of Correlations},
Advanced Series in Nonlinear Dynamics, vol.~16,
World Scientific Publishing,
River Edge, NJ,
2000.

\bibitem[BT07]{Baladi_Tsujii_AnisotropicSpaces_2007}
V.~Baladi and M.~Tsujii,
\emph{Anisotropic Hölder and Sobolev Spaces for Hyperbolic Diffeomorphisms},
Annales de l'Institut Fourier \textbf{57} (2007),
no.~1,
127--154,
\url{https://doi.org/10.5802/aif.2253}.

\bibitem[Bal18]{Baladi_DynamicalZetaFunctions_2018}
V.~Baladi,
\emph{Dynamical Zeta Functions and Dynamical Determinants for Hyperbolic Maps: A Functional Approach},
Ergebnisse der Mathematik und ihrer Grenzgebiete. 3. Folge, vol.~68,
Springer,
Cham,
2018.

\bibitem[BKL02]{Blank_Keller_Liverani_RPF_2002}
M.~Blank, G.~Keller, and C.~Liverani,
\emph{Ruelle-Perron-Frobenius Spectrum for Anosov Maps},
Nonlinearity \textbf{15} (2002),
1905--1973.

\bibitem[BG09]{BochiGourmelon}
J.~Bochi and N.~Gourmelon,
\emph{Some characterizations of domination},
Mathematische Zeitschrift \textbf{263} (2009),
221--231.

\bibitem[Boc+26]{BockerBortolottiCastroSantana2026}
C.~Bocker, R.~Bortolotti, A.~Castro, and S.~Santana,
\emph{Regularity, Linear Response Formula and Differentiability of the Free Energy for Non-uniformly Expanding Local Homeomorphisms},
Journal of Statistical Physics \textbf{193} (2026),
36,
\url{https://doi.org/10.1007/s10955-026-03593-3}.

\bibitem[BDP03]{BonattiDiazPujals2003}
C.~Bonatti, L. J.~Díaz, and E. R.~Pujals,
\emph{A {$C^1$}-generic dichotomy for diffeomorphisms: Weak forms of hyperbolicity or infinitely many sinks or sources},
Annals of Mathematics \textbf{158} (2003),
no.~2,
355--418,
\url{https://doi.org/10.4007/annals.2003.158.355}.

\bibitem[BDV05]{BonattiDiazViana2005}
C.~Bonatti, L. J.~Díaz, and M.~Viana,
\emph{Dynamics Beyond Uniform Hyperbolicity: A Global Geometric and Probabilistic Perspective},
Encyclopaedia of Mathematical Sciences, vol.~102,
Springer,
Berlin, Heidelberg,
2005,
\url{https://doi.org/10.1007/b138174}.

\bibitem[BV00]{BonattiViana2000}
C.~Bonatti and M.~Viana,
\emph{{SRB} measures for partially hyperbolic systems whose central direction is mostly contracting},
Israel Journal of Mathematics \textbf{115} (2000),
157--193,
\url{https://doi.org/10.1007/BF02810585}.

\bibitem[Bow75]{Bowen75}
R.~Bowen,
\emph{Equilibrium States and the Ergodic Theory of {Anosov} Diffeomorphisms},
Lecture Notes in Mathematics, vol.~470,
Springer-Verlag,
Berlin-New York,
1975.

\bibitem[BG97]{Boyarsky_Gora_LawsOfChaos_1997}
A.~Boyarsky and P.~Góra,
\emph{Laws of Chaos: Invariant Measures and Dynamical Systems in One Dimension},
1st ed.,
Birkhäuser,
Boston, MA,
1997,
\url{https://doi.org/10.1007/978-1-4612-2020-9}.

\bibitem[CF26]{Castorrini_Fernando_2026}
R.~Castorrini and K.~Fernando,
\emph{Dolgopyat estimate for partially hyperbolic systems: limit theorems and exponential mixing},
2026,
arXiv:2611.06314,
\url{https://arxiv.org/abs/2611.06314}.

\bibitem[CL22]{CastorriniLiverani2022}
R.~Castorrini and C.~Liverani,
\emph{Quantitative statistical properties of two-dimensional partially hyperbolic systems},
Advances in Mathematics \textbf{409} (2022),
108625,
\url{https://doi.org/10.1016/j.aim.2022.108625}.

\bibitem[CV13]{CastroVarandas2013}
A.~Castro and P.~Varandas,
\emph{Equilibrium states for non-uniformly expanding maps: Decay of correlations and strong stability},
Annales de l'Institut Henri Poincaré C, Analyse non linéaire \textbf{30} (2013),
no.~2,
225--249,
\url{https://doi.org/10.1016/j.anihpc.2012.07.004}.

\bibitem[de 04]{Castro2004}
A. A.~{de Castro Júnior},
\emph{Fast mixing for attractors with a mostly contracting central direction},
Ergodic Theory and Dynamical Systems \textbf{24} (2004),
no.~1,
17--44,
\url{https://doi.org/10.1017/S0143385703000294}.

\bibitem[Dek12]{Dekimpe2012}
K.~Dekimpe,
\emph{What an infra-nilmanifold endomorphism really should be \ldots},
Topological Methods in Nonlinear Analysis \textbf{40} (2012),
no.~1,
111--136,
\url{https://www.tmna.ncu.pl/static/published/2012/v40n1-05.pdf}.

\bibitem[DD16]{DekimpeDere2016}
K.~Dekimpe and J.~Deré,
\emph{Expanding maps and non-trivial self-covers on infra-nilmanifolds},
Topological Methods in Nonlinear Analysis \textbf{47} (2016),
no.~1,
347--368,
\url{https://doi.org/10.12775/TMNA.2016.010}.

\bibitem[Der17]{Dere2017}
J.~Deré,
\emph{Gradings on {Lie} algebras with applications to infra-nilmanifolds},
Groups, Geometry, and Dynamics \textbf{11} (2017),
no.~1,
105--120,
\url{https://doi.org/10.4171/GGD/390}.

\bibitem[Dol00]{Dolgopyat2000}
D.~Dolgopyat,
\emph{On dynamics of mostly contracting diffeomorphisms},
Communications in Mathematical Physics \textbf{213} (2000),
no.~1,
181--201,
\url{https://doi.org/10.1007/s002200000238}.

\bibitem[DKR24]{DKRH}
D.~Dolgopyat, A.~Kanigowski, and F.~{Rodríguez Hertz},
\emph{Exponential mixing implies Bernoulli},
Annals of Mathematics \textbf{199} (2024),
no.~3,
1225--1292,
\url{https://doi.org/10.4007/annals.2024.199.3.5}.

\bibitem[ES68]{EpsteinShub1968}
D.~Epstein and M.~Shub,
\emph{Expanding endomorphisms of flat manifolds},
Topology \textbf{7} (1968),
no.~2,
139--141,
\url{https://doi.org/10.1016/0040-9383(68)90022-0}.

\bibitem[Gou06]{GouezelTails}
S.~Gouëzel,
\emph{Decay of correlations for nonuniformly expanding systems},
Bulletin de la Société Mathématique de France \textbf{134} (2006),
no.~1,
1--31,
\url{https://doi.org/10.24033/bsmf.2500}.

\bibitem[GL06]{Gouezel_Liverani_2006}
S.~Gouëzel and C.~Liverani,
\emph{Banach spaces adapted to {Anosov} systems},
Ergodic Theory and Dynamical Systems \textbf{26} (2006),
no.~1,
189--217,
\url{https://doi.org/10.1017/S0143385705000374}.

\bibitem[Gro81]{Gromov1981}
M.~Gromov,
\emph{Groups of polynomial growth and expanding maps},
Publications Mathématiques de l'IHÉS \textbf{53} (1981),
53--78,
With an appendix by Jacques Tits,
\url{https://doi.org/10.1007/BF02698687}.

\bibitem[HH01]{Hennion_Herve_2001_quasicompact}
H.~Hennion and L.~Hervé,
\emph{Limit Theorems for {Markov} Chains and Stochastic Properties of Dynamical Systems by Quasi-Compactness},
Lecture Notes in Mathematics, vol.~1766,
Springer,
Berlin,
2001.

\bibitem[ILP16]{Iglesias_Lizana_Portela_RobustTransitivity2016}
J.~Iglesias, C.~Lizana, and A.~Portela,
\emph{Robust transitivity for endomorphisms admitting critical points},
Proc. Amer. Math. Soc. \textbf{144} (2016),
no.~3,
1235--1250,
\url{https://doi.org/10.1090/proc/12799}.

\bibitem[KH95]{Katok_Hasselblatt_1995}
A.~Katok and B.~Hasselblatt,
\emph{Introduction to the Modern Theory of Dynamical Systems},
Encyclopedia of Mathematics and its Applications, vol.~54,
Cambridge University Press,
Cambridge,
1995,
With a supplementary chapter by Katok and Leonardo Mendoza.

\bibitem[Liz+24]{LIZANA_POTRIE_PUJALS_RANTER_2024}
C.~Lizana, R.~Potrie, E. R.~Pujals, and W.~Ranter,
\emph{Robust transitivity and domination for endomorphisms displaying critical points},
Ergodic Theory and Dynamical Systems \textbf{44} (2024),
no.~2,
594--629,
\url{https://doi.org/10.1017/etds.2023.25}.

\bibitem[LP13]{LizanaPujals}
C.~Lizana and E.~Pujals,
\emph{Robust transitivity for endomorphisms},
Ergodic Theory and Dynamical Systems \textbf{33} (2013),
1082--1114.

\bibitem[Mal25]{Maldonado_SRB_Bernoulli_2025}
A.~Maldonado,
\emph{Exponentially mixing {SRB} measures are {Bernoulli}},
2025,
arXiv:2504.04044 [math.DS],
\url{https://doi.org/10.48550/arXiv.2504.04044}.

\bibitem[Mel03]{Melo_EssentialNorm_2003}
S. T.~Melo,
\emph{Norm closure of classical pseudodifferential operators does not contain {Hörmander}'s class},
2003,
arXiv:math/0312261,
\url{https://arxiv.org/abs/math/0312261}.

\bibitem[Nau19]{Naud_CircleExtensions_2019}
F.~Naud,
\emph{On the rate of mixing of circle extensions of {Anosov} maps},
Journal of Spectral Theory \textbf{9} (2019),
no.~3,
791--824,
\url{https://doi.org/10.4171/JST/263}.

\bibitem[Rue78]{Ruelle_ThermodynamicFormalism_1978}
D.~Ruelle,
\emph{Thermodynamic Formalism: The Mathematical Structures of Classical Equilibrium Statistical Mechanics},
Addison-Wesley Publishing Company,
Reading, Massachusetts,
1978,
With a foreword by Giovanni Gallavotti.

\bibitem[Rue86]{Ruelle_LocatingResonances_1986}
D.~Ruelle,
\emph{Locating Resonances for Axiom {A} Dynamical Systems},
Journal of Statistical Physics \textbf{44} (1986),
no.~3--4,
281--292,
\url{https://doi.org/10.1007/BF01011300}.

\bibitem[Sar20]{Sarig_IntroductionTransferOperator_2020}
O.~Sarig,
\emph{Introduction to the Transfer Operator Method},
in Winter School on Dynamics,
Hausdorff Research Institute for Mathematics, Bonn,
2020,
Lecture notes.

\bibitem[Tay81]{Taylor_PseudoDifferentialOperators_1981}
M. E.~Taylor,
\emph{Pseudodifferential Operators},
Princeton Mathematical Series, vol.~34,
Princeton University Press,
Princeton, NJ,
1981.

\bibitem[Tei20]{Teixeira_ConservativePasting_2020}
P.~Teixeira,
\emph{On the conservative pasting lemma},
Ergodic Theory and Dynamical Systems \textbf{40} (2020),
no.~5,
1402--1440,
\url{https://doi.org/10.1017/etds.2018.81}.

\bibitem[Tsu23]{Tsujii_VirtuallyExpandingDynamics_2023}
M.~Tsujii,
\emph{Virtually expanding dynamics},
Kyushu Journal of Mathematics \textbf{77} (2023),
no.~2,
291--298,
\url{https://doi.org/10.2206/kyushujm.77.291}.

\bibitem[Won99]{Wong_IntroPseudoDiffOps_1999}
M. W.~Wong,
\emph{An Introduction to Pseudo-Differential Operators},
1st ed.,
Series on Analysis, Applications and Computation, vol.~6,
World Scientific Publishing Co. Inc.,
Singapore,
1999,
\url{https://doi.org/10.1142/3931}.

\bibitem[Yan23]{Yang2023}
J.~Yang,
\emph{Geometrical and measure-theoretic structures of maps with a mostly expanding center},
Journal of the Institute of Mathematics of Jussieu \textbf{22} (2023),
no.~2,
919--959,
\url{https://doi.org/10.1017/S1474748021000335}.

\bibitem[You98]{Young1998}
L.-S.~Young,
\emph{Statistical properties of dynamical systems with some hyperbolicity},
Annals of Mathematics \textbf{147} (1998),
no.~3,
585--650,
\url{https://doi.org/10.2307/120960}.

\bibitem[You99]{Young1999}
L.-S.~Young,
\emph{Recurrence times and rates of mixing},
Israel Journal of Mathematics \textbf{110} (1999),
153--188,
\url{https://doi.org/10.1007/BF02808180}.

\end{thebibliography}

\end{document}